\documentclass[12pt,leqno]{amsart}
\usepackage{enumerate}
\usepackage{amsrefs}
\usepackage{amsfonts, amsmath, amssymb, amscd, amsthm, bm, cancel}
\usepackage{url}
\usepackage{graphicx}
\usepackage[
linktocpage=true,colorlinks,citecolor=magenta,linkcolor=blue,urlcolor=magenta]{hyperref}
\usepackage{multicol}
\usepackage{comment}
\usepackage[margin=1in]{geometry}
\makeatletter
\@namedef{subjclassname@2020}{\textup{2020} Mathematics Subject Classification}
\makeatother
\theoremstyle{plain} \newtheorem{thm}{Theorem}[section]
\theoremstyle{plain} \newtheorem{prop}[thm]{Proposition}
\theoremstyle{plain} 
\theoremstyle{definition} 
\theoremstyle{plain} \newtheorem{cor}[thm]{Corollary}
\theoremstyle{plain} \newtheorem{lem}[thm]{Lemma}
\theoremstyle{plain} 
\theoremstyle{remark} 
\theoremstyle{plain} 
 
\theoremstyle{definition}
\newtheorem*{ack}{Acknowledgments}
\theoremstyle{plain}

 \numberwithin{equation}{section}
 \allowdisplaybreaks

\newcommand{\bR}{\mathbb{R}}
\newcommand{\bZ}{\mathbb{Z}}

\newcommand{\bT}{\mathbb{T}}

\newcommand{\tr}{\mathrm{tr}}

\newcommand{\supp}{\mathrm{supp}}

\newcommand{\loc}{\mathrm{loc}}
\newcommand{\Crit}{\mathrm{Crit}}

\newcommand{\sgn}{\mathrm{sgn}}
\newcommand{\osc}{\mathrm{osc}}

\newcommand{\divg}{\mathrm{div}}

\newcommand{\cD}{\mathcal{D}}
\newcommand{\cA}{\mathcal{A}}

\newcommand{\bS}{\mathbb{S}}
\newcommand{\bC}{\mathbb{C}}

\newcommand{\la}{\langle}
\newcommand{\ra}{\rangle}

\begin{document}
\title[Critical points on surfaces]{Many critical points for eigenfunctions on closed surfaces}

\author{Pingxin Gu}
\address{Yau Mathematical Sciences Center, Tsinghua University, Beijing 100084, P.R. China}
\email{\href{mailto:gupingxin@tsinghua.edu.cn}{gupingxin@tsinghua.edu.cn}}

\author{Shing-Tung Yau}
\address{Yau Mathematical Sciences Center, Tsinghua University, Beijing 100084, P.R. China}
\email{\href{mailto:styau@tsinghua.edu.cn}{styau@tsinghua.edu.cn}}



\begin{abstract}
We prove that, for a smooth Riemannian metric on a closed connected orientable surface not diffeomorphic to the torus, the number of critical points of a Laplace eigenfunction tends to infinity with its eigenvalue. 
\end{abstract}

\maketitle

\section{Introduction}\label{sec-1}
A classical question in spectral geometry is how the geometry of a surface is reflected in the eigenvalues and eigenfunctions of its Laplacian. Let $M$ be a closed connected orientable smooth surface, and let $g$ be a smooth Riemannian metric on $M$. Write $\Delta$ for the Laplace-Beltrami operator of $g$. The eigenvalues of $-\Delta$, counted with multiplicity, form a sequence
\[
0=\lambda_0<\lambda_1\leq \lambda_2\leq \cdots\to\infty.
\]
Unless otherwise stated, all functions are real-valued. The eigenspace corresponding to $\lambda_0=0$ consists of the constant functions. The critical points of eigenfunctions have long been studied in spectral geometry. For a nonconstant eigenfunction $u$, we denote its critical set by
\[
\Crit(u)=\{x\in M:\nabla u(x)=0\}.
\]
The second author asked how the number of critical points of an eigenfunction changes as the eigenvalue increases \cites{Yau82}; see also \cite{Yau93}. Jakobson and Nadirashvili \cite{JN99} constructed a metric on $\bT^2$ admitting a sequence of eigenfunctions whose eigenvalues tend to infinity while the number of critical points remains bounded. In \cite{Yau06}, the second author expressed the expectation that, for a generic metric, the number of critical points should be unbounded as the eigenvalue increases.

The metric in the example of Jakobson and Nadirashvili has the form $q(x)(dx^2+dy^2)$ and is therefore invariant under translation in the $y$-direction. This raises a converse question. If the number of critical points stays bounded along a sequence of eigenfunctions with eigenvalues tending to infinity, must the metric admit a global symmetry?

Our first result gives an affirmative answer.
\begin{thm}\label{thm-main1}
Let $g$ be a smooth Riemannian metric on $M$. Suppose that there is a sequence of eigenfunctions $u_j$ such that for some integer $N$, 
\[
-\Delta u_j=\lambda_ju_j,\qquad \lambda_j\to\infty,\qquad \#\Crit(u_j)\leq N.
\]
Then $g$ admits a nontrivial Killing field on $M$.
\end{thm}

A closed orientable surface admitting a nontrivial Killing field has genus at most one. It remains to exclude the genus-zero case. Eremenko, Jakobson and Nadirashvili \cite{EJN07} discussed wavelength rescaling about maximum points of eigenfunctions and conjectured that every bounded entire solution of the planar Helmholtz equation has infinitely many critical points. Inspired by this discussion, we study planar limits arising from sequences with uniformly bounded numbers of critical points. We use the topology of $\bS^2$ to select the rescaling centers and exclude plane-wave limits, and exploit the energy estimates inherited from the original sequence to obtain the required oscillation.
\begin{thm}\label{thm-main2}
Let $g$ be a smooth Riemannian metric on $\bS^2$. For every sequence of eigenfunctions satisfying
\[
-\Delta u_j=\lambda_ju_j,\qquad \lambda_j\to \infty,
\]
we have
\[
\#\Crit(u_j)\to \infty.
\]
\end{thm}

Combining Theorem \ref{thm-main1} and Theorem \ref{thm-main2} with Proposition \ref{prop-structtorus} yields the following result.
\begin{thm}
Suppose that $(M,g)$ admits a sequence of eigenfunctions satisfying, for some integer $N$,
\[
-\Delta u_j=\lambda_ju_j,\qquad \lambda_j\to \infty,\qquad \#\Crit(u_j)\leq N.
\]
Then $M$ is diffeomorphic to $\bT^2$, and $(M,g)$ is isometric to
\[
(\bR^2/\Gamma,q(x)(dx^2+dy^2)),
\]
where $\Gamma\subset \bR^2$ is a lattice and $q$ is a smooth positive function satisfying
\[
q(x+a)=q(x)\qquad \forall x\in \bR\text{ and }(a,b)\in \Gamma.
\]
\end{thm}

Together with the example of Jakobson and Nadirashvili \cite{JN99}, this shows that the torus is the only closed connected orientable surface admitting a metric with such a sequence.

Theorem \ref{thm-main1} also implies that, for a generic metric on $M$, the number of critical points tends to infinity with the eigenvalue. Here generic means that the statement holds on a residual subset of the space of smooth Riemannian metrics equipped with the $C^{\infty}$ topology. Indeed, the local perturbation theorem of Beig, Chru\'sciel and Schoen \cite[Theorem 3.1]{BCS05}, together with the Baire category argument in \cite[Section 4]{BCS05}, gives a residual set of metrics admitting no nontrivial local Killing field. 

The paper is organized as follows. In Section \ref{sec-2}, we use a weighted identity to estimate the logarithmic energy in terms of the number of critical points. In Section \ref{sec-3}, we introduce auxiliary tensors and derive estimates for the gradient projection. In Section \ref{sec-4}, we establish compactness and derive the limiting equations. In Section \ref{sec-5}, we prove that the limits are smooth away from finitely many points. A complete flat metric on the regular set allows us to choose the local Killing fields consistently and extend the resulting field across those points, which proves Theorem \ref{thm-main1}. 

Sections \ref{sec-6} and \ref{sec-7} exclude the spherical case. In Section \ref{sec-6}, we construct a nonzero planar limit which is not a plane wave, control the averages of its logarithmic energy, and establish an oscillation restriction inherited from the counting bound. In Section \ref{sec-7}, energy and Bessel coefficient estimates yield a uniform asymptotic expansion that contradicts this restriction, proving Theorem \ref{thm-main2}.

The appendix collects the Bessel identities and tensor estimates used in the proofs.

\begin{ack}
    The authors thank Tianjiao Nie and Yuan Zhou for their valuable help with the Lean formalization of this paper.\footnote{The Lean source code is available at \url{https://github.com/ivwumupy/CriticalPoint}.}
    The first author is supported by the Shuimu Tsinghua Scholar Program.
\end{ack}

\section{The energy and logarithmic energy of eigenfunctions}\label{sec-2}
Let $K$ denote the Gaussian curvature of $(M,g)$. Let $\nabla$ denote the Levi-Civita connection of $g$, and write $\Delta=\divg \nabla$ for the Laplace-Beltrami operator. Let $u$ be an eigenfunction satisfying $-\Delta u=\lambda u$ with $\lambda>0$. 

We identify $1$-forms with their metric-dual vector fields and symmetric covariant $2$-tensors with their associated self-adjoint endomorphisms, retaining the same notation. These identifications, divergences and norms use $g$ unless another metric is specified. Tensor norms are Hilbert-Schmidt norms. A subscript $0$ indicates that the Euclidean metric is used for differential operators, tensor identifications and norms. 

\subsection{The energy of eigenfunctions}
We assume that $\#\Crit(u)\leq N$, so every critical point is isolated. For each $p\in \Crit(u)$, let $i_p$ denote the Poincar\'e-Hopf index of $\nabla u$ at $p$. At a nondegenerate critical point, $i_p=\sgn\det \nabla^2u(p)$; it is $+1$ at a local extremum and $-1$ at a saddle point. More generally, $i_p\leq 1$ at every isolated critical point; see, for example, \cite[Proposition 1]{Sim74}.

For any self-adjoint endomorphism $H$, the two-dimensional Cayley-Hamilton identities give
\begin{align}\label{eq-CH}
H^2-(\tr H)H+(\det H)I=0\qquad \text{and}\qquad |H|^2=(\tr H)^2-2\det H.
\end{align}
In the following energy computations, we write $H=\nabla^2u$. 

In \cite{Yau97}, the second author used the auxiliary function $|\nabla u|^2+cu^2$ to estimate the distance from a critical point to the nodal set. Here we take $c=\lambda$. The resulting energy
\[
E=|\nabla u|^2+\lambda u^2
\]
satisfies a divergence identity on the regular set of $u$. The energy vanishes only at critical points on the nodal set. For related uses of this energy, see, for example, \cite{HW07}. We define the logarithmic energy by $v=\log E$ on $\{E>0\}$. 
\begin{prop}\label{prop-divgEuu}
On the regular set of $u$,
\begin{align}
\divg\frac{\nabla E}{|\nabla u|^2}=2K.
\end{align}
\end{prop}
\begin{proof}
Differentiating $E$ gives
\begin{align}
\nabla E=2\nabla^2u\nabla u+2\lambda u\nabla u=2(H+\lambda uI)\nabla u.
\end{align}
Since $\tr H=-\lambda u$, the Cayley-Hamilton identity \eqref{eq-CH} gives
\begin{align}\label{eq-Euu}
\la \nabla E,\nabla |\nabla u|^2\ra=4\la (H+\lambda uI)\nabla u,H\nabla u\ra=-4\det H|\nabla u|^2.
\end{align}
On the other hand, by the Bochner formula
\[
\frac{1}{2}\Delta|\nabla u|^2=|\nabla^2u|^2+\la \nabla u,\nabla \Delta u\ra+K|\nabla u|^2,
\]
we have
\begin{align}\label{eq-DE}
\Delta E=2|\nabla^2u|^2-2\lambda^2u^2+2K|\nabla u|^2=-4\det H+2K|\nabla u|^2.
\end{align}
Combining \eqref{eq-Euu} and \eqref{eq-DE}, we obtain
\[
\divg\frac{\nabla E}{|\nabla u|^2}=\frac{\Delta E}{|\nabla u|^2}-\frac{\la \nabla E,\nabla |\nabla u|^2\ra}{|\nabla u|^4}=2K.
\]
\end{proof}

\subsection{A weighted critical point identity}
We now integrate the divergence identity on the complement of small disks about the critical points of $u$. The boundary term at a critical point $p$ records both its index $i_p$ and the value $E(p)=\lambda u(p)^2$. Zelditch \cite[Proposition 6.1]{Zel13} obtained a related weighted identity for Morse eigenfunctions on surfaces. We give a direct proof of the identity below for weights of the form $F(E)$, extending the identity to eigenfunctions with finitely many critical points.
\begin{prop}\label{prop-Zel13}
Let $u$ be an eigenfunction with $-\Delta u=\lambda u$, $\lambda>0$, and finitely many critical points. For every continuous piecewise $C^1$ function $F$ defined on a neighborhood of $E(M)$, we have
\begin{align}\label{eq-Zel13}
\int_MF'(E)\frac{|\nabla E|^2}{|\nabla u|^2}dV=4\pi \sum_{p\in \Crit(u)}i_pF(\lambda u(p)^2)-2\int_MKF(E)dV.
\end{align}
\end{prop}
\begin{proof}
On the regular set, Proposition \ref{prop-divgEuu} and the chain rule give, almost everywhere,
\[
\divg\left(F(E)\frac{\nabla E}{|\nabla u|^2}\right)=F'(E)\frac{|\nabla E|^2}{|\nabla u|^2}+2KF(E).
\]
We next calculate the flux at a critical point. Choose isothermal coordinates $(x,y)$ centered at $p\in \Crit(u)$, with $g=e^{2\sigma}(dx^2+dy^2)$, and denote by $B_r$ the Euclidean disk of radius $r$. For sufficiently small $r$, the disk $B_r$ contains no other critical point. Parametrize $\partial B_r$ by $(x,y)=(r\cos\theta,r\sin\theta)$, $0\leq \theta\leq 2\pi$. Then
\[
\partial_r=\cos\theta\partial_x+\sin\theta\partial_y,\qquad \partial_{\theta}=-r\sin\theta\partial_x+r\cos\theta\partial_y.
\]
The outward unit normal and arclength element satisfy
\[
\nu=e^{-\sigma}\partial_r,\qquad d\ell=e^{\sigma}rd\theta.
\]
The definition of the index $i_p$ gives
\[
\int_0^{2\pi}\frac{u_x\partial_{\theta}u_y-u_y\partial_{\theta}u_x}{u_x^2+u_y^2}d\theta=2\pi i_p.
\]
Differentiating the energy and using the eigenfunction equation gives
\[
re^{2\sigma}E_r=-2(u_x\partial_{\theta}u_y-u_y\partial_{\theta}u_x)-2r\sigma_r(u_x^2+u_y^2).
\]
Consequently,
\begin{align}\label{eq-divergbr}\begin{aligned}
\int_{\partial B_r}\frac{\partial_{\nu}E}{|\nabla u|^2}d\ell=&\int_0^{2\pi}\frac{e^{-\sigma}E_r}{e^{-2\sigma}(u_x^2+u_y^2)}e^{\sigma}rd\theta\\
=&-2\int_0^{2\pi}\frac{u_x\partial_{\theta}u_y-u_y\partial_{\theta}u_x}{u_x^2+u_y^2}d\theta-2\int_0^{2\pi}r\sigma_r d\theta\\
=&-4\pi i_p-2\int_{\partial B_r}\sigma_{\nu}d\ell=-4\pi i_p+2\int_{B_r}KdV,
\end{aligned}\end{align}
where we use the divergence theorem and $K=-e^{-2\sigma}\Delta_0\sigma$ in the last equality. To insert the weight, for $\epsilon>0$, define
\[
F_{\epsilon}(s)=\int_{E(p)}^s\chi_{\{|t-E(p)|>\epsilon\}}F'(t)dt.
\]
These functions vanish near $E(p)$, are uniformly Lipschitz, and converge uniformly to $F-F(E(p))$. Moreover, 
\[
\frac{|\nabla E|^2}{|\nabla u|^2}\leq 4\|\nabla^2u+\lambda ug\|^2_{\infty}.
\]
Thus $F_{\epsilon}(E)\frac{\nabla E}{|\nabla u|^2}$ vanishes near $p$, extends as a locally Lipschitz field across $p$ for each fixed $\epsilon$, and has uniformly bounded divergence on $B_r$:
\[
\left|\int_{\partial B_r}F_{\epsilon}(E)\frac{\partial_{\nu}E}{|\nabla u|^2}d\ell\right|=\left|\int_{B_r}\divg\left(F_{\epsilon}(E)\frac{\nabla E}{|\nabla u|^2}\right)dV\right|\leq C|B_r|.
\]
For fixed $r$, letting $\epsilon\to 0$ in the boundary integral yields
\[
\int_{\partial B_r}(F(E)-F(E(p)))\frac{\partial_{\nu}E}{|\nabla u|^2}d\ell=O(r^2).
\]
Combining this estimate with \eqref{eq-divergbr} gives
\[\begin{aligned}
\lim_{r\to 0}\int_{\partial B_r}F(E)\frac{\partial_{\nu}E}{|\nabla u|^2}d\ell=&\lim_{r\to 0}\left(-4\pi i_pF(E(p))+2F(E(p))\int_{B_r}KdV+O(r^2)\right)\\
=&-4\pi i_pF(E(p)).
\end{aligned}\]
The outward unit normal to the punctured surface is $-\nu$ on each boundary circle. The divergence theorem and $E(p)=\lambda u(p)^2$ now give \eqref{eq-Zel13}.
\end{proof}

Adding a constant to $F$ leaves the identity unchanged. Indeed, let $\chi(M)$ denote the Euler characteristic of $M$. The constant terms cancel by the Poincar\'e-Hopf formula
\[
\sum_{p\in \Crit(u)}i_p=\chi(M)
\]
and the Gauss-Bonnet theorem
\[
\int_MKdV=2\pi \chi(M).
\]
Subtracting $\min_{E(M)}F$, we may assume that $0\leq F\leq \osc(F)$ on $E(M)$. Since $i_p\leq 1$, we have $i_pF(E(p))\leq \osc(F)$ at every critical point, and \eqref{eq-Zel13} gives
\begin{align}\label{eq-F'oscF}
\int_MF'(E)\frac{|\nabla E|^2}{|\nabla u|^2}dV\leq (4\pi N+2\|K\|_1)\osc(F).
\end{align}
Recall that $v=\log E$ on $\{E>0\}$. Set $C_0=4\pi N+2\|K\|_1$. 
\begin{prop}\label{prop-esth}
For every nonnegative piecewise continuous function $h$ on $\bR$,
\begin{align}
\int_Mh(v)\frac{E}{|\nabla u|^2}|\nabla v|^2dV\leq C_0\int_{\bR}h(t)dt.
\end{align}
\end{prop}
\begin{proof}
First, suppose that $h$ has compact support, and define
\[
F(s)=\int_{-\infty}^{\log s}h(t)dt,\qquad s>0.
\]
Then $F$ vanishes near $s=0$ and extends by zero to $s\leq 0$ as a continuous piecewise $C^1$ function. Moreover, $F'(s)=h(\log s)/s$ almost everywhere, and
\[
\osc(F)\leq \int_{\bR}h(t)dt.
\]
Applying \eqref{eq-F'oscF} and using $\nabla E=E\nabla v$, we obtain
\[
\int_Mh(v)\frac{E}{|\nabla u|^2}|\nabla v|^2dV=\int_MF'(E)\frac{|\nabla E|^2}{|\nabla u|^2}dV\leq C_0\int_{\bR}h(t)dt.
\]
For a general nonnegative piecewise continuous function $h$, apply this estimate to $h_L(t)=h(t)\chi_{[-L,L]}(t)$. Since $h_L\uparrow h$ as $L\to \infty$, the monotone convergence theorem gives the desired inequality.
\end{proof}

\subsection{The energy estimate and asymptotic averages}
By strong unique continuation \cite{Aro57} (see also \cite{Che76}), at each point $p$ with $E(p)=0$, the eigenfunction $u$ has a finite vanishing order $\alpha\geq 2$. In isothermal coordinates $(x,y)$ centered at $p$, its leading homogeneous Taylor term is a nonzero harmonic polynomial. Writing $r=\sqrt{x^2+y^2}$, we obtain
\begin{align}\label{eq-vanishingorder}
|\nabla^ku|=O(r^{\alpha-k}),\qquad 0\leq k\leq \alpha+1,
\end{align}
and
\begin{align}\label{eq-vanishingorderE}
E=c_pr^{2\alpha-2}(1+O(r)),\qquad c_p>0.
\end{align}
Taylor's theorem also gives
\begin{align}\label{eq-vanishingorderv}
v=(2\alpha-2)\log r+O(1),\qquad |\nabla v|=O(r^{-1}).
\end{align}
These estimates imply that $v\in W^{1,p}(M)$ for every $1\leq p<2$. Multiplying $u$ by a positive constant $c$ adds $2\log c$ to $v$. We choose $c$ so that
\[
\int_MvdV=0.
\]
The Sobolev-Poincar\'e inequality gives
\begin{align}\label{eq-Poincareineq}
\|v\|_{p^{\ast}}\leq S_p\|\nabla v\|_p.
\end{align}
Here $p^{\ast}=\frac{2p}{2-p}$ is the Sobolev conjugate of $p$. Take
\begin{align}\label{eq-fRt}
f_R(t)=\frac{1}{R^2+t^2}
\end{align}
for any $R>0$. 
\begin{prop}\label{prop-estv}
Under the normalization $\int_MvdV=0$, for every $1\leq p<2$ and every $1\leq q<\infty$, there are constants $C_{q,N,g}$ and $C_{p,N,g}$ such that
\[
\|v\|_q\leq C_{q,N,g},\qquad \text{and}\qquad \|\nabla v\|_p\leq \|\frac{\sqrt{E}}{|\nabla u|}\nabla v\|_p\leq C_{p,N,g}.
\]
\end{prop}
\begin{proof}
By the Sobolev-Poincar\'e inequality and the finite volume of $M$, it suffices to show $\|\frac{\sqrt{E}}{|\nabla u|}\nabla v\|_p$ is uniformly bounded for every $1\leq p<2$. Indeed, H\"older's inequality, Proposition \ref{prop-esth} and the Sobolev-Poincar\'e inequality give
\[\begin{aligned}
\|\frac{\sqrt{E}}{|\nabla u|}\nabla v\|_p=&\|(\sqrt{f_R(v)}\frac{\sqrt{E}}{|\nabla u|}\nabla v)\sqrt{R^2+v^2}\|_p\\
\leq&\|\sqrt{f_R(v)}\frac{\sqrt{E}}{|\nabla u|}\nabla v\|_2\|\sqrt{R^2+v^2}\|_{p^{\ast}}\\
\leq&\left(C_0\int_{\bR}f_R(t)dt\right)^{1/2}(\|R\|_{p^{\ast}}+\|v\|_{p^{\ast}})\\
\leq&\left(\frac{C_0\pi}{R}\right)^{1/2}\left(R|M|^{1/p^{\ast}}+S_p\|\frac{\sqrt{E}}{|\nabla u|}\nabla v\|_p\right).
\end{aligned}\]
With $R=4\pi C_0S_p^2$, the coefficient of the last norm is $1/2$. Absorbing this term gives
\[
\|\frac{\sqrt{E}}{|\nabla u|}\nabla v\|_p\leq 4\pi C_0S_p|M|^{1/p^{\ast}}.
\]
Given $1\leq q<\infty$, choose $p<2$ sufficiently close to $2$ that $q\leq p^{\ast}$. The $L^q$ bound for $v$ then follows from \eqref{eq-Poincareineq} and the finite volume of $M$.
\end{proof}

The gradient bounds in Proposition \ref{prop-estv} also hold without normalization, since their left-hand sides are invariant under multiplication of $u$ by a nonzero constant. These bounds also determine the asymptotic averages of the ratio $\frac{|\nabla u|}{\sqrt{E}}$, which will be used to identify the limiting projection in Section \ref{sec-4}.

\begin{thm}\label{thm-weak*convergence}
For eigenfunctions satisfying $\#\Crit(u)\leq N$ with $N$ fixed, the ratio $\frac{|\nabla u|}{\sqrt{E}}$ converges to $2/\pi$ in the weak-$\ast$ topology of $L^{\infty}(M)$ as $\lambda\to\infty$. Equivalently,
\[
\int_M\phi\frac{|\nabla u|}{\sqrt{E}}dV\to \frac{2}{\pi}\int_M\phi dV,\qquad \forall \phi\in L^1(M),\qquad \lambda\to\infty.
\]
Moreover, 
\begin{align}\label{eq-measapprox}
\left|\left\{\frac{|\nabla u|}{\sqrt{E}}<\epsilon\right\}\right|\to \frac{2}{\pi}\arcsin(\epsilon)|M|,\qquad \forall 0<\epsilon<1,\qquad \lambda\to\infty.
\end{align}
\end{thm}
\begin{proof}
Let
\[
t=\frac{\lambda u^2}{E},\qquad 0\leq t\leq 1.
\]
We first compute the weak-$\ast$ limits of the powers of $t$. Fix an integer $k\geq 1$ and a smooth test function $\phi$. We integrate by parts on the complement of small disks about the zeros of $E$ and let their radii tend to zero. The boundary terms vanish, since
\[
\left|\phi t^{k-1}\frac{u}{E}\partial_{\nu}u\right|\leq \frac{\|\phi\|_{\infty}}{2\sqrt{\lambda}}
\]
by $0\leq t\leq 1$ and $2\sqrt{\lambda}|u||\nabla u|\leq E$. Thus integration by parts gives
\[\begin{aligned}
\int_M&\phi t^kdV=\int_M\left\la \nabla u,\nabla\left(\frac{\phi \lambda^{k-1}u^{2k-1}}{E^k}\right)\right\ra dV\\
=&\int_Mt^{k-1}\frac{u}{E}\la \nabla u,\nabla \phi\ra dV+(2k-1)\int_M\phi t^{k-1}(1-t)dV-k\int_M\phi t^{k-1}\la \nabla u,\frac{u\nabla v}{E}\ra dV.
\end{aligned}\]
Collecting the terms in $t^k$ gives
\[
2k\int_M\phi t^kdV-(2k-1)\int_M\phi t^{k-1}dV=\int_Mt^{k-1}\frac{u}{E}\la \nabla u,\nabla \phi-k\phi \nabla v\ra dV.
\]
The error term satisfies
\[
\left|\int_Mt^{k-1}\frac{u}{E}\la \nabla u,\nabla \phi-k\phi \nabla v\ra dV\right|\leq \frac{\|\nabla \phi\|_1+k\|\phi\|_{\infty}\|\nabla v\|_1}{2\sqrt{\lambda}}.
\]
By Proposition \ref{prop-estv}, the right-hand side tends to zero for every smooth test function $\phi$. Thus
\[
\int_M\phi\left(t^k-\frac{2k-1}{2k}t^{k-1}\right)dV\to 0.
\]
Since the expression in brackets is uniformly bounded in $L^{\infty}(M)$, density gives the same convergence for every $\phi\in L^1(M)$. Hence
\[
t^k-\frac{2k-1}{2k}t^{k-1}\overset{*}{\rightharpoonup}0\text{ in }L^{\infty}(M),\qquad \forall k\geq 1.
\]
By induction, we have
\[
t^k\overset{*}{\rightharpoonup}\frac{1}{2\pi}\int_0^{2\pi}\cos^{2k}\theta d\theta \text{ in }L^{\infty}(M),\qquad \forall k\geq 1.
\]
Uniform polynomial approximation of $t\mapsto \sqrt{1-t}$ on $[0,1]$ now gives the asserted weak-$\ast$ convergence
\[
\frac{|\nabla u|}{\sqrt{E}}=\sqrt{1-t}\overset{*}{\rightharpoonup}\frac{1}{2\pi}\int_0^{2\pi}\sqrt{1-\cos^2\theta} d\theta=\frac{2}{\pi} \text{ in }L^{\infty}(M).
\]
To prove \eqref{eq-measapprox}, we approximate $\chi_{(1-\epsilon^2,1]}(t)$ from above and below by continuous functions on $[0,1]$, apply uniform polynomial approximation, and take $\phi\equiv 1$. This yields
\[
\left|\left\{\frac{|\nabla u|}{\sqrt{E}}<\epsilon\right\}\right|\to \frac{|M|}{2\pi}\int_0^{2\pi}\chi_{(1-\epsilon^2,1]}(\cos^2\theta)d\theta=\frac{2}{\pi}\arcsin(\epsilon)|M|.
\]
\end{proof}

\section{The gradient projection}\label{sec-3}
The scalar energy estimates do not record the directions of the level curves. These directions are needed to identify a possible symmetry and are encoded by the gradient projection. Its divergence connects this directional information to the logarithmic energy. Throughout this section, $u$ is an eigenfunction satisfying
\[
-\Delta u=\lambda u\qquad \text{and}\qquad \#\Crit(u)\leq N.
\]
\subsection{The gradient projection and its divergence}
At a regular point of $u$, let $Q$ be the orthogonal projection onto the line spanned by $\nabla u$. Thus
\[
Q=\frac{\nabla u\otimes \nabla u}{|\nabla u|^2}.
\]
The complementary projection $I-Q$ is the orthogonal projection onto the tangent line to the level curve of $u$. At the finitely many critical points we assign $Q$ arbitrary values.

At every regular point, the tensor field $Q$ satisfies
\[
Q^{\ast}=Q,\qquad Q^2=Q,\qquad \tr Q=1,\qquad |Q|^2=1.
\]
\begin{prop}\label{prop-divQ}
At a regular point,
\[
\divg Q=\frac{E}{2|\nabla u|^2}(I-2Q)\nabla v.
\]
\end{prop}
\begin{proof}
On the regular set of $u$, choose a local orthonormal frame $e_1,e_2$ with $e_1=\frac{\nabla u}{|\nabla u|}$. Write $u_{ij}=\nabla^2u(e_i,e_j)$. Then by $\nabla u=|\nabla u|e_1$, we have $u_1=|\nabla u|$, $u_2=0$, and
\[\begin{aligned}
u_{11}=&\la \nabla_{e_1}(|\nabla u|e_1),e_1\ra=|\nabla u|_1,\\
u_{21}=&\la \nabla_{e_2}(|\nabla u|e_1),e_1\ra=|\nabla u|_2,\\
u_{12}=&\la \nabla_{e_1}(|\nabla u|e_1),e_2\ra=|\nabla u|\la \nabla_{e_1}e_1,e_2\ra,\\
u_{22}=&\la \nabla_{e_2}(|\nabla u|e_1),e_2\ra=|\nabla u|\la \nabla_{e_2}e_1,e_2\ra.
\end{aligned}\]
The identities $u_{12}=u_{21}$ and $u_{11}+u_{22}=\Delta u=-\lambda u$ give
\[
\nabla_{e_1}e_1=\frac{|\nabla u|_2}{|\nabla u|}e_2,\qquad \nabla_{e_2}e_1=-\frac{|\nabla u|_1+\lambda u}{|\nabla u|}e_2.
\]
Since $Q=e_1\otimes e_1$, its divergence is
\[\begin{aligned}
\divg Q=&(\divg e_1)e_1+\nabla_{e_1}e_1\\
=&\la \nabla_{e_1}e_1,e_1\ra e_1+\la \nabla_{e_2}e_1,e_2\ra e_1+\nabla_{e_1}e_1\\
=&-\frac{|\nabla u|_1+\lambda u}{|\nabla u|}e_1+\frac{|\nabla u|_2}{|\nabla u|}e_2.
\end{aligned}\]
The formula for $\nabla E$ in the proof of Proposition \ref{prop-divgEuu} gives
\[
\nabla E=2|\nabla u|((|\nabla u|_1+\lambda u)e_1+|\nabla u|_2e_2).
\]
Since $(I-2Q)e_1=-e_1$ and $(I-2Q)e_2=e_2$, comparison with the formula for $\divg Q$ proves the identity, using $\nabla E=E\nabla v$. 
\end{proof}

\begin{cor}\label{cor-I-Q}
At a regular point, 
\[
(I-Q)\divg(\frac{|\nabla u|}{\sqrt{E}}(I-Q))=-\frac{1}{2}\frac{|\nabla u|}{\sqrt{E}}(I-Q)\nabla v.
\]
Furthermore, for $1\leq p<2$,
\[
\|\divg (\frac{|\nabla u|}{\sqrt{E}}(I-Q))\|_p\leq C_{p,N,g}.
\]
\end{cor}
\begin{proof}
By direct computations,
\[\begin{aligned}
(I-Q)\divg(|\nabla u|(I-Q))=&(I-Q)^2\nabla |\nabla u|-|\nabla u|(I-Q)\divg Q\\
=&(I-Q)\nabla |\nabla u|-\frac{E}{2|\nabla u|}(I-Q)(I-2Q)\nabla v\\
=&(I-Q)(\nabla |\nabla u|-\frac{\nabla E}{2|\nabla u|})\\
=&-\frac{\lambda u}{|\nabla u|}(I-Q)\nabla u=0.
\end{aligned}\]
Applying the product rule to the factor $E^{-1/2}$ gives the first identity
\[
(I-Q)\divg(\frac{|\nabla u|}{\sqrt{E}}(I-Q))=|\nabla u|(I-Q)^2\nabla(\frac{1}{\sqrt{E}})=-\frac{1}{2}\frac{|\nabla u|}{\sqrt{E}}(I-Q)\nabla v.
\]
On the other hand, by $Q(I-Q)=0$,
\[
Q\divg(\frac{|\nabla u|}{\sqrt{E}}(I-Q))=\frac{|\nabla u|}{\sqrt{E}}Q\divg(I-Q)=-\frac{|\nabla u|}{\sqrt{E}}Q\divg Q=\frac{\sqrt{E}}{2|\nabla u|}Q\nabla v.
\]
Since the ranges of $Q$ and $I-Q$ are orthogonal, we obtain
\[\begin{aligned}
|\divg(\frac{|\nabla u|}{\sqrt{E}}(I-Q))|^2=&|-\frac{1}{2}\frac{|\nabla u|}{\sqrt{E}}(I-Q)\nabla v+\frac{\sqrt{E}}{2|\nabla u|}Q\nabla v|^2\\
=&\frac{|\nabla u|^2}{4E}|(I-Q)\nabla v|^2+\frac{E}{4|\nabla u|^2}|Q\nabla v|^2\\
\leq&\frac{E}{4|\nabla u|^2}(|(I-Q)\nabla v|^2+|Q\nabla v|^2)=\frac{E}{4|\nabla u|^2}|\nabla v|^2.
\end{aligned}\]
Since $|\frac{|\nabla u|}{\sqrt{E}}(I-Q)|\leq 1$, the boundary terms arising from integration by parts outside small disks about the critical points tend to zero with the radii. Thus the divergence computed above represents the distributional divergence on $M$, and the asserted $L^p$ bound follows from Proposition \ref{prop-estv}.
\end{proof}

\subsection{The auxiliary tensor}
The formula for $Q$ is singular at the critical points of $u$. To obtain estimates across these points, we introduce the tensor
\[
P=\frac{\nabla u\otimes \nabla u-u\nabla^2u}{E}.
\]
The tensor $P$ is smooth on $\{E>0\}$. At the finitely many points where $E=0$ we assign it arbitrary values. It is symmetric and has trace one almost everywhere. 
\begin{prop}\label{prop-divP}
On $\{E>0\}$, the tensor $P$ satisfies
\[
\divg P=-P\nabla v-K\frac{u\nabla u}{E}.
\]
\end{prop}
\begin{proof}
We have
\[
\divg(\nabla u\otimes \nabla u)=\nabla^2u\nabla u+(\Delta u)\nabla u,
\]
and the Ricci identity gives
\[
\divg(\nabla^2u)=\nabla\Delta u+K\nabla u.
\]
Applying the product rule to $EP=\nabla u\otimes \nabla u-u\nabla^2u$, we obtain
\[
\divg(EP)=-Ku\nabla u,
\]
which implies the conclusion.
\end{proof}

To use $P$ in place of $Q$ at large eigenvalues, we need to estimate their difference. The following identities express this difference in terms of $\nabla v$.
\begin{prop}\label{prop-estP-Q}
At every regular point of $u$, the following identities hold.
\[
|P-Q|^2=\frac{u^2}{2|\nabla u|^2}|\nabla v|^2,\qquad \text{and}\qquad (P-Q)\nabla v=-\frac{u|\nabla v|^2}{2|\nabla u|^2}\nabla u.
\]
\end{prop}
\begin{proof}
Use the orthonormal frame from the proof of Proposition \ref{prop-divQ}. 
\[
P-Q=\frac{|\nabla u|^2}{E}\begin{pmatrix}
1&0\\0&0
\end{pmatrix}
-\frac{u}{E}\begin{pmatrix}
|\nabla u|_1&|\nabla u|_2\\|\nabla u|_2&-|\nabla u|_1-\lambda u
\end{pmatrix}-\begin{pmatrix}
1&0\\0&0
\end{pmatrix}=-\frac{u}{2|\nabla u|}\begin{pmatrix}
v_1&v_2\\v_2&-v_1
\end{pmatrix}.
\]
Taking the Hilbert-Schmidt norm gives the first identity. Applying the matrix to $\nabla v$ gives the second
\[
(P-Q)\nabla v=-\frac{u}{2|\nabla u|}\begin{pmatrix}
v_1^2+v_2^2\\0
\end{pmatrix}=-\frac{u|\nabla v|^2}{2|\nabla u|^2}\nabla u.
\]
\end{proof}

\section{Limits of the logarithmic energies and gradient projections}\label{sec-4}
We now consider a sequence $u_j$ as in Theorem \ref{thm-main1}. The eigenfunctions $u_j$ satisfy
\[
-\Delta u_j=\lambda_ju_j,\qquad \lambda_j\to\infty,\qquad \#\Crit(u_j)\leq N
\]
for a fixed $N$. Write $E_j,v_j$, $Q_j$ and $P_j$ for the energy, logarithmic energy, gradient projection, and auxiliary tensor associated with $u_j$, respectively. We normalize each $u_j$ by $\int_Mv_jdV=0$.

Whenever a Sobolev function or tensor field admits a continuous representative on an open set, we use that representative without further comment.

\subsection{The limit of the logarithmic energies}
\begin{prop}\label{prop-limitv}
After passing to a subsequence, we obtain a function $v_{\infty}$ such that for every $1<p<2$ and $1\leq q<\infty$,
\[
v_j\rightharpoonup v_{\infty}\text{ in }W^{1,p}(M),\qquad \text{and}\qquad v_j\to v_{\infty}\text{ in }L^q(M).
\]
\end{prop}
\begin{proof}
Choose $1<p_k\uparrow 2$. By Proposition \ref{prop-estv} and reflexivity, a diagonal subsequence converges weakly in each $W^{1,p_k}(M)$. The continuous inclusions between these spaces identify all its weak limits with the same $v_{\infty}$ and give weak convergence for every $1<p<2$. Given $1\leq q<\infty$, choose $k$ such that $q<p_k^{\ast}$. The compact embedding $W^{1,p_k}(M)\hookrightarrow L^q(M)$ then gives $v_j\to v_{\infty}$ in $L^q(M)$ along the same subsequence.
\end{proof}

\begin{prop}\label{prop-truncationv}
The limit $v_{\infty}$ in Proposition \ref{prop-limitv} satisfies
\[
\int_Mv_{\infty}dV=0.
\]
Moreover, for every $L>0$,
\[
\int_{\{|v_{\infty}|\leq L\}}|\nabla v_{\infty}|^2 dV\leq 2C_0L.
\]
\end{prop}
\begin{proof}
The first assertion follows from strong convergence in $L^1(M)$. To prove the estimate, define the truncation
\[
T(t)=\begin{cases}
-L,&t<-L,\\
t,&|t|\leq L,\\
L,&t>L.
\end{cases}
\]
Then by Proposition \ref{prop-esth},
\[
\int_M|\nabla T(v_j)|^2dV=\int_{\{|v_j|\leq L\}}|\nabla v_j|^2dV\leq \int_M\chi_{[-L,L]}(v_j)\frac{E_j}{|\nabla u_j|^2}|\nabla v_j|^2dV\leq  2C_0L.
\]
Since $T$ is $1$-Lipschitz and $v_j\to v_{\infty}$ in $L^2(M)$, we have $T(v_j)\to T(v_{\infty})$ in $L^2(M)$. The uniform $H^1$ bound therefore gives $T(v_j)\rightharpoonup T(v_{\infty})$ in $H^1(M)$. By weak lower semicontinuity,
\[
\int_{\{|v_{\infty}|\leq L\}}|\nabla v_{\infty}|^2dV=\int_M|\nabla T(v_{\infty})|^2dV\leq \liminf_{j\to \infty}\int_M|\nabla T(v_j)|^2dV\leq 2C_0L.
\]
\end{proof}

\subsection{The limit of the gradient projections}
Weak convergence alone need not preserve the projection identity $Q_j^2=Q_j$. The divergence bound for the weighted complementary projections supplies the additional information: their determinants pass to the limit. Together with the limiting trace, this recovers a rank-one projection and yields strong convergence of $Q_j$.
\begin{prop}\label{prop-limitQ}
After passing to a further subsequence, we obtain a tensor $Q_{\infty}$ such that $Q_j\to Q_{\infty}$ in $L^q(M)$ for every $1\leq q<\infty$, and the following identities hold almost everywhere:
\begin{align}\label{eq-Qae}
Q_{\infty}^{\ast}=Q_{\infty},\qquad Q_{\infty}^2=Q_{\infty},\qquad \tr Q_{\infty}=1.
\end{align}
\end{prop}
\begin{proof}
The symmetric tensors
\[
\frac{|\nabla u_j|}{\sqrt{E_j}}(I-Q_j)
\]
are bounded in $L^{\infty}(M)$. After passing to a subsequence, we may therefore define a symmetric tensor $Q_{\infty}$ by
\begin{align}\label{eq-defi-Qinfty}
\frac{|\nabla u_j|}{\sqrt{E_j}}(I-Q_j)\rightharpoonup \frac{2}{\pi}(I-Q_{\infty})\qquad \text{in }L^2(M).
\end{align}
Taking traces and using Theorem \ref{thm-weak*convergence} gives
\[
\tr Q_{\infty}=1,\qquad \text{a.e.}
\]
We next prove that $Q_{\infty}$ is a projection. By Corollary \ref{cor-I-Q}, 
\[
\|\divg(\frac{|\nabla u_j|}{\sqrt{E_j}}(I-Q_j))\|_{L^{3/2}(M)}\leq C_{N,g}.
\]
Each tensor has determinant zero. Proposition \ref{prop-convdetT} therefore yields
\[
0=\det(\frac{2}{\pi}(I-Q_{\infty}))=\frac{4}{\pi^2}\det(I-Q_{\infty})
\]
in distributions. Since
\[
|\det(I-Q_{\infty})|\leq \frac{1}{2}|I-Q_{\infty}|^2\in L^1(M),
\]
it also holds almost everywhere. Since $Q_{\infty}$ is symmetric and has trace one, its eigenvalues are $0$ and $1$. Thus $Q_{\infty}$ is a rank-one orthogonal projection with $Q_{\infty}^2=Q_{\infty}$ almost everywhere.

Testing \eqref{eq-defi-Qinfty} against $Q_{\infty}\in L^2(M)$, we obtain
\[
\int_M\frac{|\nabla u_j|}{\sqrt{E_j}}|Q_j-Q_{\infty}|^2dV=2\int_M\frac{|\nabla u_j|}{\sqrt{E_j}}\tr((I-Q_j)Q_{\infty})dV\to \frac{4}{\pi}\int_M\tr((I-Q_{\infty})Q_{\infty})dV=0.
\]
For any $0<\epsilon<1$, using $|Q_j-Q_{\infty}|^2\leq 2$ and Theorem \ref{thm-weak*convergence}, we have
\[
\|Q_j-Q_{\infty}\|_{L^2(M)}^2\leq \frac{1}{\epsilon}\int_M\frac{|\nabla u_j|}{\sqrt{E_j}}|Q_j-Q_{\infty}|^2dV+2\left|\left\{\frac{|\nabla u_j|}{\sqrt{E_j}}<\epsilon\right\}\right|.
\]
So we have
\[
\limsup_{j\to\infty}\|Q_j-Q_{\infty}\|_{L^2(M)}^2\leq \frac{4}{\pi}\arcsin(\epsilon)|M|.
\]
Letting $\epsilon\downarrow 0$, we conclude that
\[
Q_j\to Q_{\infty}\qquad \text{in }L^2(M).
\]
The uniform bound $|Q_j-Q_{\infty}|\leq \sqrt{2}$ then gives convergence in every $L^q(M)$ with $1\leq q<\infty$.
\end{proof}

\begin{prop}\label{prop-divgQ}
The limit $Q_{\infty}$ in Proposition \ref{prop-limitQ} belongs to $ W^{1,p}(M)$ for every $1<p<2$, 
and
\begin{align}\label{eq-divQinfty}
\divg Q_{\infty}=-Q_{\infty}\nabla v_{\infty}\qquad \text{ a.e.}
\end{align}
\end{prop}
\begin{proof}
By \eqref{eq-defi-Qinfty},
\begin{align}\label{eq-divglimQ}
\divg(\frac{|\nabla u_j|}{\sqrt{E_j}}(I-Q_j))\to -\frac{2}{\pi}\divg Q_{\infty}\quad \text{in }\cD'(M).
\end{align}
By Corollary \ref{cor-I-Q}, for every $1<p<2$, it follows that
\[
\divg Q_{\infty}\in L^p(M).
\]
Since $Q_{\infty}$ is bounded, symmetric, and has trace one, Lemma \ref{lem-inregT} gives $Q_{\infty}\in W^{1,p}_{\loc}(M)$. A finite covering of the compact surface $M$ then yields
\[
Q_{\infty}\in W^{1,p}(M).
\]
It remains to identify its divergence. Fix $f\in C_c^{\infty}(\bR)$. Proposition \ref{prop-divP} gives
\begin{align}\label{eq-divgfP}
\divg(f(v_j)P_j)=(f'-f)(v_j)P_j\nabla v_j-Kf(v_j)\frac{u_j\nabla u_j}{E_j}.
\end{align}
Because $f$ has compact support, $f(v_j)P_j$ vanishes near the zero set of $E_j$ and extends smoothly by zero there. Thus \eqref{eq-divgfP} holds globally in distributions. Combining Propositions \ref{prop-esth} and \ref{prop-estP-Q} with the bounds $u_j^2\leq \frac{E_j}{\lambda_j}$ and $\frac{|u_j||\nabla u_j|}{E_j}\leq \frac{1}{2\sqrt{\lambda_j}}$, we obtain
\[\begin{aligned}
\|f(v_j)(P_j-Q_j)\|_{L^2(M)}^2=&\int_M|f(v_j)|^2\frac{u_j^2}{2|\nabla u_j|^2}|\nabla v_j|^2dV\\
\leq& \frac{C_0}{2\lambda_j}\int_{\bR}|f(t)|^2dt,\\
\|(f'-f)(v_j)(P_j-Q_j)\nabla v_j\|_{L^1(M)}\leq& \frac{1}{4\sqrt{\lambda_j}}\int_M|(f'-f)(v_j)|\frac{E_j}{|\nabla u_j|^2}|\nabla v_j|^2dV\\
\leq& \frac{C_0}{4\sqrt{\lambda_j}}\int_{\bR}|f'(t)-f(t)|dt,\\
\|Kf(v_j)\frac{u_j\nabla u_j}{E_j}\|_{L^1(M)}\leq& \frac{\|K\|_{L^1(M)}\|f\|_{\infty}}{2\sqrt{\lambda_j}}.
\end{aligned}\]
All three terms tend to zero. By Propositions \ref{prop-limitv} and \ref{prop-limitQ}, $f(v_j)Q_j\to f(v_{\infty})Q_{\infty}$ in $L^2(M)$. This gives
\[
f(v_j)P_j\to f(v_{\infty})Q_{\infty}\qquad \text{in }L^2(M).
\]
Moreover, $(f'-f)(v_j)Q_j\to (f'-f)(v_{\infty})Q_{\infty}$ in $L^3(M)$ and $\nabla v_j\rightharpoonup \nabla v_{\infty}$ in $L^{3/2}(M)$ yield
\[
(f'-f)(v_j)Q_j\nabla v_j\to (f'-f)(v_{\infty})Q_{\infty}\nabla v_{\infty}\quad \text{in }\cD'(M).
\]
Passing to the limit in \eqref{eq-divgfP}, we obtain
\[
\divg(f(v_{\infty})Q_{\infty})=(f'-f)(v_{\infty})Q_{\infty}\nabla v_{\infty}
\]
in distributions. Both $Q_{\infty}$ and $f(v_{\infty})$ belong to $W^{1,p}(M)\cap L^{\infty}(M)$. The Sobolev product and chain rules thus give
\[
\divg(f(v_{\infty})Q_{\infty})=f(v_{\infty})\divg Q_{\infty}+f'(v_{\infty})Q_{\infty}\nabla v_{\infty}.
\]
Substituting and canceling the $f'$-terms yields
\[
f(v_{\infty})(\divg Q_{\infty}+Q_{\infty}\nabla v_{\infty})=0,\qquad \text{a.e.}
\]
Since $f$ is arbitrary and $v_{\infty}$ is finite almost everywhere, \eqref{eq-divQinfty} follows.
\end{proof}

\subsection{Transverse rigidity}
At a regular point of $u_j$, the projection $I-Q_j$ selects the direction tangent to the level curve. We show that the component of $\nabla v_{\infty}$ in the limiting tangent direction vanishes. The argument uses the divergence estimate for the weighted projection $\frac{|\nabla u_j|}{\sqrt{E_j}}(I-Q_j)$ from Corollary \ref{cor-I-Q}.
\begin{prop}\label{prop-I-Qnablav}
The limits of Proposition \ref{prop-limitv} and Proposition \ref{prop-limitQ} satisfy
\begin{align}\label{eq-I-Qinfty}
(I-Q_{\infty})\nabla v_{\infty}=0\qquad \text{ a.e.}
\end{align}
\end{prop}
\begin{proof}
By Corollary \ref{cor-I-Q}, the convergence in \eqref{eq-divglimQ} also holds weakly in $L^{3/2}(M)$. By Proposition \ref{prop-limitv}, $v_j\to v_{\infty}$ in both $L^2(M)$ and $L^3(M)$. Together with \eqref{eq-defi-Qinfty}, these convergences allow us to pass to the limit in the following product identity:
\[\begin{aligned}
\frac{|\nabla u_j|}{\sqrt{E_j}}(I-Q_j)\nabla v_j=&\divg(v_j\frac{|\nabla u_j|}{\sqrt{E_j}}(I-Q_j))-v_j\divg(\frac{|\nabla u_j|}{\sqrt{E_j}}(I-Q_j))\\
\to&\divg(v_{\infty}\frac{2}{\pi}(I-Q_{\infty}))-v_{\infty}\divg(\frac{2}{\pi}(I-Q_{\infty}))\\
=&\frac{2}{\pi}(I-Q_{\infty})\nabla v_{\infty}\quad \text{in }\cD'(M).
\end{aligned}\]
On the other hand, Corollary \ref{cor-I-Q} gives
\begin{align}\label{eq-I-Qdivg}
(I-Q_j)\divg(\frac{|\nabla u_j|}{\sqrt{E_j}}(I-Q_j))=-\frac{|\nabla u_j|}{2\sqrt{E_j}}(I-Q_j)\nabla v_j.
\end{align}
Since $Q_j\to Q_{\infty}$ in $L^3(M)$, we may pass to the limit and obtain
\[
(I-Q_{\infty})\divg(I-Q_{\infty})=-\frac{1}{2}(I-Q_{\infty})\nabla v_{\infty}
\]
in distributions. By Propositions \ref{prop-limitQ} and \ref{prop-divgQ},
\[
(I-Q_{\infty})\divg(I-Q_{\infty})=(I-Q_{\infty})Q_{\infty}\nabla v_{\infty}=0.
\]
Thus $(I-Q_{\infty})\nabla v_{\infty}=0$ in distributions and, since it belongs to $L^{3/2}(M)$, almost everywhere.
\end{proof}

\section{Local and global structure of the limit}\label{sec-5}
The limiting equations initially hold only in Sobolev spaces. The discrete nature of the circular flux provides the local regularity, and then the local Killing fields. To make the local fields globally consistent and extend them across the singular points of the limits, we use the corresponding complete flat conformal metric.

\subsection{Quantization of the circular flux}
Choose an open set $\Omega$ compactly contained in an isothermal chart, and write $g=e^{2\sigma}(dx^2+dy^2)$. In this and the next subsection, $B_r(c)$ denotes the Euclidean disk of radius $r$ centered at $c$, and $\nu_0$ and $d\ell_0$ denote its Euclidean outward unit normal and arclength element. We use the coordinate representations of Appendix \ref{sec-A.3}.

By Proposition \ref{prop-limitQ}, $Q_{\infty}$ is a rank-one orthogonal projection almost everywhere. Its matrix in the coordinate frame $(\partial_x,\partial_y)$, denoted by the same symbol, is symmetric because the coordinates are isothermal. Thus
\begin{align}\label{eq-Qform}
Q_{\infty}=\frac{1}{2}\begin{pmatrix}
1+a&b\\b&1-a
\end{pmatrix},\qquad a^2+b^2=1\qquad\text{ a.e.}
\end{align}
Here $a,b\in W^{1,p}(\Omega)$ for all $1<p<2$ by Proposition \ref{prop-divgQ}.

Set $w=v_{\infty}+\sigma$. This combination absorbs the derivatives of the conformal factor in the equations for $a$ and $b$. By Proposition \ref{prop-limitv}, $w\in W^{1,p}(\Omega)$ for every $1<p<2$. In these coordinates, $\Delta_0w=e^{2\sigma}(\Delta v_{\infty}-K)$ in distributions. The condition $a^2+b^2=1$ makes $(a,b)$ circle-valued. The derivative identities below relate its winding around a circle to the flux of $w$, which is the source of the flux quantization.
\begin{prop}\label{prop-derivativeab}
The following identities hold almost everywhere in $\Omega$:
\[
(a_x,b_x)=2w_y(-b,a),\qquad (a_y,b_y)=-2w_x(-b,a).
\]
\end{prop}
\begin{proof}
By the form \eqref{eq-Qform}, we have
\[
\divg_0Q_{\infty}=\frac{1}{2}\begin{pmatrix}a_x+b_y\\b_x-a_y\end{pmatrix}.
\]
Combining this expression with Proposition \ref{prop-divgT} and equations \eqref{eq-divQinfty} and \eqref{eq-I-Qinfty} gives
\[\begin{aligned}
\frac{1}{2}\begin{pmatrix}a_x+b_y\\b_x-a_y\end{pmatrix}=&e^{2\sigma}\divg Q_{\infty}-(2Q_{\infty}-I)\nabla_0\sigma\\
=&-e^{2\sigma}\nabla v_{\infty}-(2Q_{\infty}-I)\nabla_0\sigma\\
=&-\nabla_0v_{\infty}-(2Q_{\infty}-I)\nabla_0\sigma\\
=&-(2Q_{\infty}-I)\nabla_0(v_{\infty}+\sigma)=-(2Q_{\infty}-I)\nabla_0w.
\end{aligned}\]
Multiplying by $-(2Q_{\infty}-I)$ and using $aa_x+bb_x=aa_y+bb_y=0$, we obtain
\[
\begin{pmatrix}w_x\\w_y\end{pmatrix}=-\frac{1}{2}\begin{pmatrix}a & b\\b&-a\end{pmatrix}\begin{pmatrix}a_x+b_y\\b_x-a_y\end{pmatrix}=-\frac{1}{2}\begin{pmatrix}ab_y-ba_y\\-ab_x+ba_x\end{pmatrix}.
\]
Since $(a_x,b_x)$ and $(a_y,b_y)$ are both parallel to the unit vector $(-b,a)$, the preceding identity gives
\[
(a_x,b_x)=2w_y(-b,a),\qquad (a_y,b_y)=-2w_x(-b,a).
\]
\end{proof}

\begin{thm}\label{thm-integerflux}
For each center $c\in \Omega$ and almost every $r$ with $\overline{B_r(c)}\subset \Omega$, the outward flux of $w$ satisfies
\[
\int_{\partial B_r(c)}\partial_{\nu_0}w d\ell_0\in \pi \bZ.
\]
\end{thm}
\begin{proof}
We parametrize $\partial B_r(c)$ by
\[
\gamma(t)=c+r(\cos t,\sin t),\qquad 0\leq t\leq 2\pi.
\]
Then the outward unit normal at $\gamma(t)$ is $\nu_0=(\cos t,\sin t)$. By Sobolev slicing and Fubini's theorem, for almost every admissible $r$ we have 
\[
a\circ\gamma,b\circ\gamma,w\circ \gamma\in W^{1,p}(\bS^1),\qquad \partial_{\nu_0}w\circ \gamma\in L^1(\bS^1),
\]
and the identities of Proposition \ref{prop-derivativeab} hold almost everywhere on $\partial B_r(c)$. Fix such an $r$. Applying the chain rule along $\gamma$ and using these identities, we obtain, for almost every $t\in [0,2\pi]$, 
\[\begin{aligned}
\frac{d}{dt}(a,b)(\gamma(t))=&-r\sin t(a_x,b_x)+r\cos t(a_y,b_y)\\
=&-2r(w_x\cos t+w_y\sin t)(-b,a)\\
=&-2r\partial_{\nu_0}w(-b,a),
\end{aligned}\]
where all quantities on the right are evaluated at $\gamma(t)$. Define
\[
F(t):=2r\int_0^t\partial_{\nu_0}w(\gamma(s))ds.
\]
Then we have
\[
\frac{d}{dt}\left(\begin{pmatrix}
\cos F(t)&-\sin F(t)\\\sin F(t)&\cos F(t)
\end{pmatrix}\begin{pmatrix}
a(\gamma(t))\\b(\gamma(t))
\end{pmatrix}\right)=0\qquad \text{a.e.}
\]
The rotated vector is absolutely continuous and has derivative zero almost everywhere, so it is constant. By periodicity, rotation through $F(2\pi)$ fixes the initial unit vector. Hence $F(2\pi)\in 2\pi \bZ$, and the flux satisfies
\[
\int_{\partial B_r(c)}\partial_{\nu_0}w d\ell_0=r\int_0^{2\pi}\partial_{\nu_0}w(\gamma(s))ds\in \pi \bZ.
\]
\end{proof}

\subsection{Smoothness on a disk}
By Theorem \ref{thm-integerflux}, the flux of $w$ across a circle is an integer multiple of $\pi$ for each center and almost every admissible radius. We will find a disk on which the absolute value of this flux is strictly less than $\pi$. The flux must therefore vanish, and we will use this to prove that $w$ is harmonic on the disk.
\begin{thm}\label{thm-smoothdisk}
There is a nonempty disk $D_0\Subset \Omega$ on which $v_{\infty}$ and $Q_{\infty}$ are smooth.
\end{thm}
\begin{proof}
Choose a smooth cutoff function $\chi$ such that
\[
0\leq \chi\leq 1,\qquad \chi|_{[-1,1]}\equiv 1,\qquad \chi|_{(-2,2)^c}\equiv 0,\qquad |\chi'|\leq 2.
\]
For each positive integer $m$, set $\chi_m(t)=\chi(t/m)$. Since $w=v_{\infty}+\sigma$, Proposition \ref{prop-truncationv} gives
\[\begin{aligned}
\int_{\Omega\cap \{|w|<2m\}}|\nabla_0w|^2dxdy\leq 2\int_{\{|v_{\infty}|<2m+\|\sigma\|_{\infty}\}}|\nabla v_{\infty}|^2dV+2\int_{\Omega}|\nabla_0\sigma|^2dxdy\leq C_{\Omega}m.
\end{aligned}\]
Since $\chi_m'$ vanishes outside $(-2m,2m)$ and $|\chi_m'|\leq \frac{2}{m}$, we obtain
\[
\int_{\Omega}2|\chi_m(w)\chi_m'(w)||\nabla_0w|^2dxdy\leq \frac{4}{m}\int_{\Omega\cap \{|w|<2m\}}|\nabla_0w|^2dxdy\leq C_{\Omega}.
\]
Choose an integer $k>C_{\Omega}/\pi$ and pairwise disjoint disks $D_1,\ldots,D_k$ whose closures are contained in $\Omega$. For each positive integer $m$, at least one of these disks satisfies the estimate
\[
\int_{D_j}2|\chi_m(w)\chi_m'(w)||\nabla_0w|^2dxdy\leq \frac{C_{\Omega}}{k}<\pi.
\]
Since there are only finitely many disks, there exist a disk $D_0$ and a sequence $m_l\to\infty$ such that
\[
\int_{D_0}2|\chi_{m_l}(w)\chi_{m_l}'(w)||\nabla_0w|^2dxdy<\pi\qquad \forall l.
\]
For each $m$, set
\[
(A,B)=\chi_m(w)(a,b).
\]
The product rule and Proposition \ref{prop-derivativeab} give
\[\begin{aligned}
(A_x,B_x)=&\chi_m'(w)w_x(a,b)+2\chi_m(w)w_y(-b,a),\\
(A_y,B_y)=&\chi_m'(w)w_y(a,b)-2\chi_m(w)w_x(-b,a).
\end{aligned}\]
Since $(a,b)$ and $(-b,a)$ are orthonormal, taking squared norms gives
\[
|\nabla_0A|^2+|\nabla_0B|^2=(\chi_m'(w)^2+4\chi_m(w)^2)|\nabla_0w|^2.
\]
The truncation estimate above now gives $A,B\in H^1(\Omega)$. The same derivative formulas yield
\[
AB_x-BA_x=2\chi_m(w)^2w_y,\qquad AB_y-BA_y=-2\chi_m(w)^2w_x.
\]
Approximating $A$ and $B$ locally in $H^1$ by smooth functions gives the following identity in distributions.
\[\begin{aligned}
\divg_0(\chi_m(w)^2\nabla_0w)=&\frac{1}{2}(\partial_y(AB_x-BA_x)-\partial_x(AB_y-BA_y))\\
=&A_yB_x-A_xB_y\\
=&2\chi_m(w)\chi_m'(w)|\nabla_0w|^2.
\end{aligned}\]
Fix $c\in D_0$. By the weak divergence theorem on balls, for almost every $r$ with $\overline{B_r(c)}\subset D_0$, the following identity holds for all $l$, since the sequence $m_l$ is countable.
\[
\int_{\partial B_r(c)}\chi_{m_l}(w)^2\partial_{\nu_0}w d\ell_0=\int_{B_r(c)}2\chi_{m_l}(w)\chi_{m_l}'(w)|\nabla_0w|^2dxdy.
\]
Restrict further to the radii selected in the proof of Theorem \ref{thm-integerflux}. Since $w$ is continuous on each such circle, we may choose $l$ so that $m_l>\max_{\partial B_r(c)}|w|$. Then
\[
\left|\int_{\partial B_r(c)}\partial_{\nu_0}wd\ell_0\right|\leq \int_{D_0}2|\chi_{m_l}(w)\chi_{m_l}'(w)||\nabla_0w|^2dxdy<\pi.
\]
By Theorem \ref{thm-integerflux},
\[
\int_{\partial B_r(c)}\partial_{\nu_0}wd\ell_0=0.
\]
We claim $w$ is harmonic in $D_0$. In fact, for any fixed $\phi\in C_c^{\infty}(D_0)$, choose $0<h<d(\supp\phi,\partial D_0)$. Then for any $c\in \supp \phi$,
\[
\int_{B_h(c)}\nabla_0w(x)\cdot (x-c)dx=\int_0^hr\left(\int_{\partial B_r(c)}\partial_{\nu_0}w d\ell_0\right)dr=0.
\]
Multiplying by $-\phi(c)/h^4$, integrating in $c$, and applying Fubini's theorem, we obtain
\[
\int_{D_0}\nabla_0w(x)\cdot\left(\frac{1}{h^4}\int_{B_h(x)}(c-x)\phi(c)dc\right)dx=0.
\]
Taylor's formula for the zero extension of $\phi$ gives, uniformly in $x$ as $h\downarrow 0$,
\[
\frac{1}{h^4}\int_{B_h(x)}(c-x)\phi(c)dc\to \frac{\pi}{4}\nabla_0\phi(x).
\]
Since $\nabla_0w\in L^1(D_0)$, it follows that
\[
\int_{D_0}\nabla_0w\cdot \nabla_0\phi dxdy=0.
\]
By Weyl's lemma, $w$ is smooth on $D_0$, and so is $v_{\infty}=w-\sigma$. Proposition \ref{prop-derivativeab} now expresses the first weak derivatives of $(a,b)$ as linear combinations of $a,b$ with smooth coefficients. Starting from $a,b\in L^{\infty}$, induction gives $a,b\in W^{k,\infty}_{\loc}(D_0)$ for every $k$. Thus $Q_{\infty}$ is smooth. 
\end{proof}

\subsection{Local Killing fields}
By Theorem \ref{thm-smoothdisk}, $v_{\infty}$ and $Q_{\infty}$ are smooth on $D_0$. Hence $Q_{\infty}$ is an orthogonal projection at every point of $D_0$ by Proposition \ref{prop-limitQ}, and the identities \eqref{eq-divQinfty} and \eqref{eq-I-Qinfty} hold pointwise on $D_0$. The kernel of $Q_{\infty}$ gives the candidate symmetry direction. The limiting equations determine the factor $e^{-v_{\infty}}$ that turns a local unit field in this direction into a Killing field.
\begin{prop}\label{prop-isoparametric}
After shrinking the disk, we can find a Killing field $X$ such that
\[
Q_{\infty}X=0,\qquad |X|=e^{-v_{\infty}}.
\]
\end{prop}
\begin{proof}
Choose a smooth vector field $Y$ such that $Q_{\infty}Y$ is nonzero at the center of the disk. After shrinking the disk, define
\[
n=\frac{Q_{\infty}Y}{|Q_{\infty}Y|}.
\]
Then $Q_{\infty}=n\otimes n$. Choose a smooth unit vector field $e$ orthogonal to $n$. Then the equation in Proposition \ref{prop-I-Qnablav} gives
\begin{align}\label{eq-nablav=nn}
\nabla v_{\infty}=Q_{\infty}\nabla v_{\infty}=n(v_{\infty})n,
\end{align}
and hence $e(v_{\infty})=0$. Since $Q_{\infty}=n\otimes n$, the product rule and Proposition \ref{prop-divgQ} give
\[
(\divg n)n+\nabla_nn=-n(v_{\infty})n.
\]
As $\nabla_nn$ is orthogonal to $n$, it follows that
\[
\nabla_nn=0,\qquad \divg n =-n(v_{\infty}).
\]
Since $n,e$ form an orthonormal frame, we obtain
\[
\nabla_ne=0,\qquad \nabla_ee=n(v_{\infty})n.
\]
Set
\[
X=e^{-v_{\infty}}e.
\]
Using $e(v_{\infty})=0$, we compute
\[
\nabla_nX=-e^{-v_{\infty}}n(v_{\infty})e,\qquad \nabla_eX=e^{-v_{\infty}}n(v_{\infty})n.
\]
Thus
\[
\la \nabla_nX,n\ra =\la \nabla_eX,e\ra=0,\qquad \la\nabla_nX,e\ra+\la \nabla_eX,n\ra=0.
\]
Therefore $X$ is a Killing field. By construction, $Q_{\infty}X=0$ and $|X|=e^{-v_{\infty}}>0$.
\end{proof}

\subsection{A global Killing field}
The local fields are determined only up to sign, so their existence does not yet give a global Killing field. The conformal metric $\hat g=e^{2v_{\infty}}g$ makes them unit parallel fields. Its flatness and completeness allow these local choices to be compared on a Euclidean covering, while the behavior at the singular points determines whether the resulting field extends across them. Let $D$ be the set of points in $M$ near which $v_{\infty}$ and $Q_{\infty}$ do not both have smooth representatives.
\begin{prop}\label{prop-globalhatg}
The set $D$ is finite. On $M\setminus D$, the metric $\hat g=e^{2v_{\infty}}g$ is flat and complete, and $Q_{\infty}$, viewed as an endomorphism using $g$, is parallel with respect to $\hat g$. Moreover, if $p\in D$ and $(x,y)$ are isothermal coordinates centered at $p$, with $g=e^{2\sigma}(dx^2+dy^2)$, then
\[
v_{\infty}+\sigma=-\log r+\psi,\qquad r=\sqrt{x^2+y^2},
\]
where $\psi$ is harmonic on a disk about $p$.
\end{prop}
\begin{proof}
Fix an open set $\Omega$ compactly contained in an isothermal chart. In the proof of Theorem \ref{thm-smoothdisk}, we chose an integer $k>C_{\Omega}/\pi$ and showed that among any $k$ pairwise disjoint disks compactly contained in $\Omega$, there is one on which $v_{\infty}$ and $Q_{\infty}$ are smooth. If $D\cap \Omega$ contained $k$ points, we could take disjoint disks centered at these points. This gives a contradiction. A finite cover of $M$ by such sets proves that $D$ is finite.

The proof of Proposition \ref{prop-isoparametric} applies on every sufficiently small disk in $M\setminus D$. It gives a Killing field $X$ satisfying
\[
Q_{\infty}X=0,\qquad |X|=e^{-v_{\infty}}.
\]
Since $Q_{\infty}\nabla v_{\infty}=\nabla v_{\infty}$, we have $X(v_{\infty})=0$. Thus $X$ is also a Killing field for $\hat g$, and $|X|_{\hat g}=1$. For every vector field $Y$, the Killing equation gives
\[
\hat g(\hat\nabla_XX,Y)=-\hat g(\hat\nabla_YX,X)=-\frac{1}{2}Y(|X|_{\hat g}^2)=0.
\]
Hence $\hat\nabla_XX=0$. Since $\hat\nabla X$ is skew-adjoint on a two-dimensional tangent space and has $X$ in its kernel, it vanishes. Therefore $X$ is parallel. Its perpendicular unit field is also parallel, so $\hat g$ is flat. Since $Q_{\infty}$ is the orthogonal projection onto the line perpendicular to $X$, it is parallel as well.

It remains to examine the metric near $D$. Fix $p\in D$ and take an isothermal disk centered at $p$ containing no other point of $D$. Write
\[
g=e^{2\sigma}(dx^2+dy^2),\qquad w=v_{\infty}+\sigma.
\]
Since $\hat g=e^{2w}(dx^2+dy^2)$ is flat, $w$ is harmonic on the punctured disk. Moreover, $w\in L^2$ by Proposition \ref{prop-limitv}. Its harmonic expansion in polar coordinates therefore has the form
\[
w=\alpha \log r+\psi,
\]
where $\psi$ is harmonic on the whole disk. If $\alpha=0$, then $w$ extends smoothly across $p$. The regularity argument in the proof of Theorem \ref{thm-smoothdisk} then shows that $Q_{\infty}$ is smooth across $p$, contrary to $p\in D$. Hence $\alpha\neq 0$.

Since $v_{\infty}=\alpha \log r+\psi -\sigma$ and $\alpha\neq 0$, we have $\nabla v_{\infty}\neq 0$ on a sufficiently small punctured disk. Since $(I-Q_{\infty})\nabla v_{\infty}=0$, we may take
\[
n=\frac{\nabla v_{\infty}}{|\nabla v_{\infty}|},\qquad Q_{\infty}=n\otimes n.
\]
As in the proof of Proposition \ref{prop-isoparametric}, the equation $\divg Q_{\infty}=-Q_{\infty}\nabla v_{\infty}$ gives $\divg n=-n(v_{\infty})$. In the coordinates,
\[
(v_{\infty})_x=\frac{\alpha x}{r^2}+\psi_x-\sigma_x,\qquad (v_{\infty})_y=\frac{\alpha y}{r^2}+\psi_y-\sigma_y.
\]
Since $\psi$ and $\sigma$ are smooth across the origin, these expressions give
\[
\divg n=e^{-\sigma}\left(\frac{\sgn \alpha}{r}+O(1)\right),\qquad n(v_{\infty})=e^{-\sigma}\left(\frac{|\alpha|}{r}+O(1)\right).
\]
Comparing the coefficients of $\frac{1}{r}$ gives $\sgn \alpha=-|\alpha|$, and hence $\alpha=-1$. It follows that near $p$,
\[
\hat g=\frac{e^{2\psi}}{r^2}(dx^2+dy^2).
\]
Since $\psi$ is bounded there, every curve approaching $p$ has infinite $\hat g$-length. As $D$ is finite and $M$ is compact, $\hat g$ is complete on $M\setminus D$.
\end{proof}

\begin{proof}[Proof of Theorem \ref{thm-main1}]
The surface $M\setminus D$ is connected and inherits the orientation of $M$. By Proposition \ref{prop-globalhatg}, its universal Riemannian cover with respect to $\hat g$ is the Euclidean plane. Every deck transformation preserves orientation. An orientation-preserving Euclidean isometry whose linear part is not the identity has a fixed point. Since the deck transformations act freely, they are all translations.

The lift of $Q_{\infty}$ is a constant rank-one projection on the plane. Choose a constant unit vector in its kernel. This vector is invariant under translations and hence descends to a $\hat g$-parallel unit field $X$ on $M\setminus D$. It satisfies
\[
Q_{\infty}X=0,\qquad |X|=e^{-v_{\infty}}.
\]
Thus, on every sufficiently small disk, $X$ agrees up to a constant sign with the Killing field constructed in Proposition \ref{prop-isoparametric}. Hence $X$ is a Killing field for $g$ on $M\setminus D$.

Fix $p\in D$. In the isothermal coordinates of Proposition \ref{prop-globalhatg}, write
\[
X=A(x,y)\partial_x+B(x,y)\partial_y.
\] 
On the punctured disk, the $xx$, $yy$, and $xy$ components of the Killing equation for $g=e^{2\sigma}(dx^2+dy^2)$ give
\[\begin{aligned}
A_x+A\sigma_x+B\sigma_y=&0,\\
B_y+A\sigma_x+B\sigma_y=&0,\\
A_y+B_x=&0.
\end{aligned}\]
Subtracting the first two equations gives $A_x=B_y$, while the third gives $A_y=-B_x$. Hence
\[
A_{xx}+A_{yy}=B_{yx}-B_{xy}=0,\qquad B_{xx}+B_{yy}=-A_{yx}+A_{xy}=0.
\]
Thus $A$ and $B$ are harmonic on the punctured disk. Since $|X|_{\hat g}=1$, Proposition \ref{prop-globalhatg} gives
\[
A^2+B^2=e^{-2(v_{\infty}+\sigma)}=r^2e^{-2\psi}.
\]
Both functions tend to zero as $r\to 0$. Their harmonic expansions therefore extend across the origin, with $A(0,0)=B(0,0)=0$. This extends $X$ across $p$ as a smooth Killing field for $g$. Extending across each point of $D$ gives a global Killing field on $M$, nonzero on $M\setminus D$.
\end{proof}

\subsection{Surfaces with a global Killing field}
A closed orientable surface of genus greater than $1$ admits no nontrivial Killing field $X$. Indeed, the zeros of a nontrivial Killing field on a surface are isolated and have index $+1$; see \cite{Kob58}. The Poincar\'e-Hopf theorem therefore gives
\[
\chi(M)=\#\{p\in M:X(p)=0\}\geq 0.
\]
Consequently, $M$ is diffeomorphic to either $\bS^2$ or $\bT^2$. We will exclude the spherical case in Sections \ref{sec-6} and \ref{sec-7}. In the torus case, the flat conformal metric has no singular points and gives a Euclidean lattice quotient. Invariance along the Killing field then reduces the conformal factor to a function of one coordinate.

\begin{prop}\label{prop-structtorus}
Suppose that $M$ is diffeomorphic to $\bT^2$. Then $D=\emptyset$, and
\[
(M,g)\cong (\bR^2/\Gamma,q(x)(dx^2+dy^2)),
\]
where $\Gamma\subset \bR^2$ is a lattice and $q$ is smooth and positive, and
\[
q(x+a)=q(x),\qquad \forall x\in \bR\text{ and } (a,b)\in \Gamma.
\]
\end{prop}
\begin{proof}
Since $\#D=\chi(M)=0$, the covering constructed in the proof of Theorem \ref{thm-main1} realizes $(M,\hat g)$ as $\bR^2/\Gamma$, where compactness implies that the group of translations $\Gamma$ is a lattice. The lift of $X$ is a parallel unit field for $\hat g$. Choose coordinates on the covering such that
\[
\hat g=dx^2+dy^2,\qquad X=\partial_y.
\]
Since $X(v_{\infty})=0$, the lifted function $v_{\infty}$ depends only on $x$. Thus, setting
\[
q(x)=e^{-2v_{\infty}(x)},
\]
we obtain
\[
g=q(x)(dx^2+dy^2).
\]
The required periodicity follows from invariance under deck transformations.
\end{proof}

\section{Rescaling and oscillation on the sphere}\label{sec-6}
The existence of a Killing field does not by itself exclude spherical topology. Further information about the oscillation of the eigenfunctions is therefore needed. At the wavelength scale, the rescaled equation approaches the planar Helmholtz equation, while the counting bound imposes a restriction on the oscillation of the resulting limit.

Suppose that $M$ is diffeomorphic to $\bS^2$, and retain the sequence
\[
-\Delta u_j=\lambda_ju_j,\qquad \lambda_j\to\infty,\qquad \#\Crit(u_j)\leq N.
\]
As before, write
\[
E_j=|\nabla u_j|^2+\lambda_ju_j^2,\qquad v_j=\log E_j,\qquad C_0=4\pi N+2\|K\|_{L^1(M)}.
\]
\subsection{Topological selection and wavelength rescaling}
The argument below extracts information about oscillation from the variation of the energy. A plane wave has constant energy, so estimates of this variation do not detect its nontrivial oscillation. The topology of $\bS^2$ provides a choice of rescaling centers that excludes this exceptional case.
\begin{lem}\label{lem-choiceofpoint}
For each $j$, there exists $p_j\in M$ such that
\[
(\nabla u_j\otimes \nabla u_j-u_j\nabla^2u_j)(p_j)=\frac{E_j(p_j)}{2}g(p_j).
\]
\end{lem}
\begin{proof}
The smooth symmetric tensor
\[
T_j=\nabla u_j\otimes \nabla u_j-u_j\nabla^2u_j-\frac{E_j}{2}g
\]
has trace zero. Suppose that $T_j$ is nowhere zero. Its associated self-adjoint endomorphism then has one positive and one negative eigenvalue at every point. The positive eigenspaces form a smooth line bundle. Since $M$ is simply connected, this line bundle admits a global smooth unit section. This contradicts the Poincar\'e-Hopf theorem, since $\chi(M)=2$. Consequently, $T_j(p_j)=0$ for some $p_j\in M$.
\end{proof}

After passing to a subsequence, we may assume that $p_j\to p$. Choose isothermal coordinate maps $\Phi_j$, centered at $p_j$ and rescaled at the wavelength scale, such that
\[
\Phi_j(0)=p_j,\qquad \Phi_j^{\ast}g=\frac{\rho_j}{\lambda_j}|dx|^2,\qquad \rho_j(0)=1.
\]
These maps can be obtained by translations and constant dilations in a fixed isothermal chart about $p$. Their domains contain a neighborhood of every fixed disk $\bar B_R$ for sufficiently large $j$, and
\[
\rho_j\to 1\qquad \text{in }C^{\infty}_{\loc}(\bR^2).
\]
All subsequent statements on a fixed disk are understood for sufficiently large $j$.

Choose the positive constant
\[
c_j=\left(\int_{\Phi_j(B_1)}E_jdV\right)^{-1/2},
\]
and define
\[
U_j=c_ju_j\circ\Phi_j,\qquad V_j=\log(U_j^2+\rho_j^{-1}|\nabla_0U_j|^2).
\]
The conformal transformation law gives
\[
-\Delta_0U_j=\rho_jU_j,\qquad V_j=v_j\circ\Phi_j+\log\frac{c_j^2}{\lambda_j}.
\]
So we have
\begin{align}\label{eq-normalizationc}
\int_{B_1}\rho_je^{V_j}dx=\int_{B_1}(\rho_jU_j^2+|\nabla_0U_j|^2)dx=c_j^2\int_{\Phi_j(B_1)}E_jdV=1.
\end{align}

\begin{prop}\label{prop-esthS2}
For every $R>0$ and every nonnegative piecewise continuous function $h$ on $\bR$,
\[
\int_{B_R}h(V_j)\left(1+\frac{\rho_jU_j^2}{|\nabla_0U_j|^2}\right)|\nabla_0V_j|^2dx\leq C_0\int_{\bR}h(t)dt.
\]
\end{prop}
\begin{proof}
Since $V_j-v_j\circ\Phi_j$ is constant, apply Proposition \ref{prop-esth} with a translated weight and restrict its nonnegative integrand to $\Phi_j(B_R)$. Changing variables gives the assertion.
\end{proof}

We write $f_B:=|B|^{-1}\int_Bf$.
\begin{prop}\label{prop-estvS2}
For every $R\geq 1$, $1\leq p<2$, and $1\leq q<\infty$,
\[
\|V_j-(V_j)_{B_R}\|_{L^q(B_R)}\leq C_{R,q},\qquad \text{and}\qquad \|\nabla_0V_j\|_{L^p(B_R)}\leq \left\|\sqrt{1+\frac{\rho_jU_j^2}{|\nabla_0U_j|^2}}\nabla_0V_j\right\|_{L^p(B_R)}\leq C_{R,p}.
\]
\end{prop}
\begin{proof}
The vanishing-order estimates \eqref{eq-vanishingorderv} give
\[
V_j\in W^{1,p}(B_R),\qquad 1\leq p<2.
\]
Apply Proposition \ref{prop-esthS2} with
\[
h(t)=\frac{1}{H^2+(t-(V_j)_{B_R})^2}.
\]
As in the proof of Proposition \ref{prop-estv}, H\"older's inequality and the Sobolev-Poincar\'e inequality give
\[
\left\|\sqrt{1+\frac{\rho_jU_j^2}{|\nabla_0U_j|^2}}\nabla_0V_j\right\|_{L^p(B_R)}\leq \left(\frac{\pi C_0}{H}\right)^{1/2}\left(H|B_R|^{1/p^{\ast}}+S_{R,p}\|\nabla_0V_j\|_{L^p(B_R)}\right).
\]
Choosing $H$ sufficiently large and absorbing the last term bounds the gradient. The centered $L^q$ bounds follow by taking the Sobolev exponent sufficiently large.
\end{proof}

\begin{prop}\label{prop-uniformboundV}
For every $R>0$,
\[
\sup_{B_R}V_j\leq C_R.
\]
\end{prop}
\begin{proof}
By Proposition \ref{prop-divgEuu} and the product rule, on the regular set of $u_j$,
\[\begin{aligned}
\Delta v_j=&\divg(\frac{\nabla E_j}{E_j})=\divg((1-\frac{\lambda_j u_j^2}{E_j})\frac{\nabla E_j}{|\nabla u_j|^2})\\
=&\frac{2K|\nabla u_j|^2}{E_j}+\frac{\lambda_j}{|\nabla u_j|^2}(u_j^2|\nabla v_j|^2-2u_j\la \nabla u_j,\nabla v_j\ra)\\
=&\frac{2K|\nabla u_j|^2}{E_j}-\lambda_j+\frac{\lambda_j}{|\nabla u_j|^2}|u_j\nabla v_j-\nabla u_j|^2\\
\geq &-\lambda_j-2\|K\|_{\infty}.
\end{aligned}\]
Since $v_j$ is smooth on $\{E_j>0\}$, the inequality extends to this set by continuity. For every $\epsilon>0$,
\[
\Delta \log(E_j+\epsilon)=\frac{E_j}{E_j+\epsilon}\Delta v_j+\frac{\epsilon|\nabla E_j|^2}{E_j(E_j+\epsilon)^2}\geq -\lambda_j-2\|K\|_{\infty}
\]
on $\{E_j>0\}$, and hence everywhere. By Proposition \ref{prop-estv}, $v_j\in L^1(M)$. The dominated convergence theorem gives $\log(E_j+\epsilon)\to v_j$ in $L^1(M)$ as $\epsilon\downarrow 0$. Passing to the limit yields
\[
\Delta v_j\geq -\lambda_j-2\|K\|_{\infty}
\]
in distributions. Consequently, for every fixed $R>0$,
\begin{align}\label{eq-subharmonicdistrib}
\Delta_0V_j\geq -\rho_j\left(1+\frac{2\|K\|_{\infty}}{\lambda_j}\right)\geq -C_R\quad \text{in }\cD'(B_{R+1}),
\end{align}
where we used $\rho_j\to 1$.

The normalization \eqref{eq-normalizationc} and the uniform positive lower bound for $\rho_j$ on $B_1$ imply
\[
\int_{B_1}e^{V_j}dx\leq C.
\]
Thus Jensen's inequality gives
\[
(V_j)_{B_1}\leq \log\left(\frac{1}{|B_1|}\int_{B_1}e^{V_j}dx\right)\leq C.
\]
By Proposition \ref{prop-estvS2},
\[
(V_j)_{B_{R+1}}=(V_j)_{B_1}+\frac{1}{|B_1|}\int_{B_1}((V_j)_{B_{R+1}}-V_j)dx\leq C+\frac{1}{|B_1|}\|V_j-(V_j)_{B_{R+1}}\|_{L^1(B_{R+1})}\leq C_R.
\]
For $x\in B_R$ with $e^{V_j(x)}>0$, the function
\[
y\mapsto V_j(y)+\frac{C_R}{4}|y-x|^2
\]
is subharmonic on $B_1(x)$ by \eqref{eq-subharmonicdistrib}. So we have
\[\begin{aligned}
V_j(x)\leq& \frac{1}{\pi}\int_{B_1(x)}V_j(y)dy+\frac{C_R}{8}\leq(V_j)_{B_{R+1}}+\frac{1}{\pi}\|V_j-(V_j)_{B_{R+1}}\|_{L^1(B_{R+1})}+\frac{C_R}{8}\leq C_R.
\end{aligned}\]
\end{proof}

\begin{prop}\label{prop-limitU}
There exists $U\in C^{\infty}(\bR^2)$ such that
\[\begin{aligned}
-\Delta_0U=U,\qquad \int_{B_1}(U^2+|\nabla_0U|^2)dx=1,\\
(\nabla_0 U\otimes \nabla_0 U-U\nabla_0^2U)(0)=\frac{U(0)^2+|\nabla_0U(0)|^2}{2}|dx|^2,
\end{aligned}\]
and after passing to a subsequence, 
\[
U_j\to U\qquad \text{in }C^{\infty}_{\loc}(\bR^2).
\]
\end{prop}
\begin{proof}
By Proposition \ref{prop-uniformboundV},
\[
\|U_j\|_{L^{\infty}(B_R)}\leq C_R\qquad \forall R>0.
\]
Since $-\Delta_0U_j=\rho_jU_j$ and $\rho_j\to 1$, interior elliptic estimates give
\[
\|U_j\|_{C^k(\bar B_R)}\leq C_{R,k}\qquad \forall k\geq 0.
\]
By the Arzel\`a-Ascoli theorem and a diagonal argument, a subsequence converges to some $U$ in $C^{\infty}_{\loc}(\bR^2)$. Passing to the limit in the equation and in \eqref{eq-normalizationc} yields
\[
-\Delta_0U=U,\qquad \int_{B_1}(U^2+|\nabla_0U|^2)dx=1.
\]
Pulling back the identity in Lemma \ref{lem-choiceofpoint} by $\Phi_j$ and multiplying by $c_j^2$, we obtain
\[
(\nabla_{\Phi_j^{\ast}g} U_j\otimes \nabla_{\Phi_j^{\ast}g}U_j-U_j\nabla^2_{\Phi_j^{\ast}g}U_j)(0)=\frac{U_j(0)^2+|\nabla_0U_j(0)|^2}{2}|dx|^2,
\]
where we used $\rho_j(0)=1$. Since $\Phi_j^{\ast}g=\lambda_j^{-1}\rho_j|dx|^2$, its Levi-Civita connection agrees with that of $\rho_j|dx|^2$. The convergence $\rho_j\to 1$ implies that the corresponding Christoffel symbols converge to zero. Passing to the limit then proves the identity at the origin.
\end{proof}

\begin{cor}\label{cor-notplane}
The function $U$ in Proposition \ref{prop-limitU} is not a plane wave
\[
U(x)=b\cos(\xi\cdot x+\gamma),\qquad b\in \bR\setminus\{0\},\xi\in \bS^1,\gamma\in \bR.
\]
\end{cor}
\begin{proof}
Suppose that $U$ has this form. Then
\[
U^2+|\nabla_0U|^2=b^2,\qquad \nabla_0U\otimes \nabla_0U-U\nabla_0^2U=b^2\nabla_0(\xi\cdot x)\otimes \nabla_0(\xi\cdot x).
\]
However, at the origin, by Proposition \ref{prop-limitU},
\[
\nabla_0(\xi\cdot x)\otimes \nabla_0(\xi\cdot x)=\frac{1}{2}|dx|^2,
\]
which is impossible: the left-hand side has rank one, whereas the right-hand side has rank two.
\end{proof}

\subsection{Growth of the mean logarithmic energy}
Let $U$ be the function obtained in Proposition \ref{prop-limitU}. Write
\begin{align}\label{eq-defiEvmR}
E=U^2+|\nabla_0U|^2,\qquad v=\log E,\qquad m_R=\frac{1}{|B_R|}\int_{B_R}vdx.
\end{align}
The vanishing-order calculation in \eqref{eq-vanishingorderv} applies to $U$ and gives
\[
v\in W_{\loc}^{1,p}(\bR^2),\qquad 1<p<2.
\]
Since $\rho_j\to 1$ and $U_j\to U$, Proposition \ref{prop-esthS2} and Fatou's lemma give the following estimate for nonnegative continuous compactly supported weights. Approximation of the weight and monotone convergence then give
\begin{align}\label{eq-F'oscFS2}
\int_{\{\nabla_0U\neq 0\}}h(v)\frac{E}{|\nabla_0U|^2}|\nabla_0v|^2dx\leq C_0\int_{\bR}h(t)dt
\end{align}
for every nonnegative piecewise continuous function $h$.

The growth of $m_R$ concerns averages over expanding disks, whereas the compactness estimates apply on fixed domains. Dilation turns the comparison between $B_R$ and $B_{2R}$ into a comparison between $B_1$ and $B_2$. Normalizing the logarithmic energy to have zero mean on $B_1$ then makes the same local estimates available at every scale. For $R\geq 1$, define
\[
u_R(x)=R^{-1}e^{-m_R/2}U(Rx).
\]
Then
\[
-\Delta_0u_R=R^2u_R,
\]
and its energy satisfies
\[
E_R=R^2u_R^2+|\nabla_0u_R|^2=e^{-m_R}E(Rx),
\]
and so its logarithmic energy $v_R:=\log E_R=v(Rx)-m_R$ satisfies
\[
(v_R)_{B_1}=0,\qquad (v_R)_{B_2}=m_{2R}-m_R.
\]
\begin{prop}\label{prop-estvR2}
For every $A\geq 1$, $1<p<2$, and $1\leq q<\infty$,
\[
\|v_R\|_{L^q(B_A)}\leq C_{A,q},\qquad \text{and}\qquad\|\nabla_0v_R\|_{L^p(B_A)}\leq \left\|\frac{\sqrt{E_R}}{|\nabla_0u_R|}\nabla_0v_R\right\|_{L^p(B_A)}\leq C_{A,p},\qquad R\geq 1.
\]
\end{prop}
\begin{proof}
Changing variables in \eqref{eq-F'oscFS2} and translating the weight gives
\begin{align}\label{eq-F'oscFR2}
\int_{\{\nabla_0u_R\neq 0\}}h(v_R)\frac{E_R}{|\nabla_0u_R|^2}|\nabla_0v_R|^2dx\leq C_0\int_{\bR}h(t)dt.
\end{align}
The proof of Proposition \ref{prop-estvS2}, applied on $B_A$, gives the centered $L^q$ bounds and the weighted gradient estimate. Since $(v_R)_{B_1}=0$,
\[
|(v_R)_{B_A}|=\left|\frac{1}{|B_1|}\int_{B_1}((v_R)_{B_A}-v_R)dx\right|\leq \frac{1}{|B_1|}\|v_R-(v_R)_{B_A}\|_{L^1(B_A)}\leq C_A.
\]
This proves the asserted $L^q$ bounds.
\end{proof}

\begin{prop}\label{prop-everythingR2}
Every sequence $R_i\to \infty$ has a subsequence such that
\[
v_{R_i}\rightharpoonup w\quad \text{in }W^{1,p}_{\loc}(\bR^2),\qquad v_{R_i}\to w\quad \text{in }L^q_{\loc}(\bR^2)
\]
for every $1<p<2$ and $1\leq q<\infty$. Moreover,
\[
(w)_{B_1}=0.
\]
There is a locally finite set $D\subset \bR^2$ such that $w$ is smooth and harmonic on $\bR^2\setminus D$, and, near each $z\in D$,
\begin{align}\label{eq-approxw}
w(x)=-\log |x-z|+\psi_z(x),
\end{align}
where $\psi_z$ is smooth and harmonic across $z$.
\end{prop}
\begin{proof}
Proposition \ref{prop-estvR2} and the argument of Proposition \ref{prop-limitv}, applied on increasing disks, give the asserted convergences. The identity $(v_{R_i})_{B_1}=0$ passes to the limit in $L^1(B_1)$.

We apply the proofs of Theorem \ref{thm-weak*convergence} and Propositions \ref{prop-truncationv}-\ref{prop-I-Qnablav} with compactly supported test functions and eigenvalues $R_i^2$. All the required bounds follow from \eqref{eq-F'oscFR2} and Proposition \ref{prop-estvR2}; in particular, the error in the proof of Theorem \ref{thm-weak*convergence} is $O(R_i^{-1})$.

The only additional issue is that the critical points of $u_R$ need not be isolated. Let $Q_R$ denote its gradient projection. The weighted tensor
\[
\frac{|\nabla_0u_R|}{\sqrt{E_R}}(I-Q_R)=\frac{1}{\sqrt{E_R}}\left(|\nabla_0u_R|I-\frac{\nabla_0u_R\otimes \nabla_0u_R}{|\nabla_0u_R|}\right)
\]
is locally Lipschitz on $\{E_R>0\}$, with the numerator extended by zero at critical points. The zeros of $E_R$ are isolated by the vanishing-order expansion. The boundedness of the weighted tensor therefore removes the boundary terms around these points. Thus the distributional divergence formula used in Corollary \ref{cor-I-Q} remains valid. The remaining compactness and limit arguments of Section \ref{sec-4} therefore apply on every relatively compact disk.

Finally, the proofs of Theorems \ref{thm-integerflux}-\ref{thm-smoothdisk} and the local arguments in Proposition \ref{prop-globalhatg} apply with $\sigma=0$. They give a locally finite singular set $D$, harmonicity of $w$ off $D$, and the local expansion \eqref{eq-approxw}.
\end{proof}

\begin{prop}
We have
\begin{align}\label{eq-limsupm}
\limsup_{R\to\infty}(m_{2R}-m_R)\leq 0.
\end{align}
Consequently, for every $\epsilon>0$,
\begin{align}\label{eq-upperboundmR}
m_R\leq C_{\epsilon}+\epsilon \log R,\qquad R\geq 1.
\end{align}
\end{prop}
\begin{proof}
Let $R_i\to\infty$. By Proposition \ref{prop-everythingR2}, after passing to a subsequence,
\[
v_{R_i}\to w\qquad \text{in }L^1_{\loc}(\bR^2).
\]
For $r>0$ such that $\partial B_r\cap D=\emptyset$, remove small disks around the finitely many points of $D\cap B_r$. The divergence theorem and \eqref{eq-approxw} give
\[
\int_{\partial B_r}\partial_{\nu}w d\ell=-2\pi \#(D\cap B_r).
\]
Indeed, the flux across each inner boundary, whose normal points into the removed disk, tends to $2\pi$. We obtain
\[
\frac{d}{dr}(w)_{\partial B_r}=\frac{1}{2\pi r}\int_{\partial B_r}\partial_{\nu}wd\ell=-\frac{\#(D\cap B_r)}{r}\leq 0.
\]
The identity
\[
\frac{1}{2\pi r}\int_{\partial B_r}\log |x-z|d\ell=\log \max\{r,|z|\}
\]
and the local expansion of $w$ show that its circular averages are continuous across the singular radii. Hence $(w)_{\partial B_r}$ is nonincreasing on $(0,\infty)$. Since
\[
(w)_{B_r}=\frac{2}{r^2}\int_0^rs(w)_{\partial B_s}ds\geq \frac{2}{r^2}(w)_{\partial B_r}\int_0^rsds=(w)_{\partial B_r},
\]
we have
\[
\frac{d}{dr}(w)_{B_r}=\frac{2}{r}((w)_{\partial B_r}-(w)_{B_r})\leq 0.
\]
In particular, by the definition of $v_R$,
\[
m_{2R_i}-m_{R_i}=(v_{R_i})_{B_2}\to (w)_{B_2}\leq (w)_{B_1}=0.
\]
Every sequence tending to infinity has such a subsequence, proving \eqref{eq-limsupm}. 

Given $\epsilon>0$, choose $R_0\geq 1$ such that
\[
m_{2r}-m_r\leq \epsilon \log 2,\qquad \forall r\geq R_0.
\]
Iterating this inequality by halving the radius until it lies in $[R_0,2R_0]$, we obtain
\[
m_R-\epsilon \log R\leq \sup_{R_0\leq r\leq 2R_0}(m_r-\epsilon \log r)\qquad R\geq R_0.
\]
The supremum is finite since $v\in L^1_{\loc}(\bR^2)$. Enlarging the constant to include $1\leq R<R_0$ gives \eqref{eq-upperboundmR}.
\end{proof}

\subsection{Oscillation and critical points}
A useful consequence of the counting bound must survive local uniform convergence. If an interior value of $|U|$ strictly exceeds all boundary values of a bounded region, then $|U|$ attains a positive maximum inside, giving a critical point of $U$. The strict inequality persists under approximation, so pairwise disjoint regions of this kind produce distinct critical points of the original eigenfunctions.
\begin{prop}\label{prop-finiteregions}
Let $U$ be the limit in Proposition \ref{prop-limitU}. If $\Omega_1,\ldots,\Omega_k\subset \bR^2$ are pairwise disjoint bounded open sets and there exist $z_i\in \Omega_i$ such that
\[
|U(z_i)|>\max_{\partial\Omega_i}|U|,\qquad 1\leq i\leq k,
\]
then $k\leq N$.
\end{prop}
\begin{proof}
By local uniform convergence, for all sufficiently large $j$,
\[
|U_j(z_i)|>\max_{\partial\Omega_i}|U_j|,\qquad 1\leq i\leq k.
\]
Thus $|U_j|$ attains a positive maximum at an interior point of each $\Omega_i$. Each such point is a critical point of $U_j$. Since $U_j=c_ju_j\circ\Phi_j$, these points give $k$ distinct critical points of $u_j$. Therefore $k\leq N$.
\end{proof}

Radial oscillation with asymptotics uniform in the angular variable would produce infinitely many such regions, one in each successive period. The following corollary records the resulting obstruction.

\begin{cor}\label{cor-limasympU}
The limit in Proposition \ref{prop-limitU} cannot satisfy
\begin{align}\label{eq-limasympU}
U(r,\theta)=\sqrt{\frac{2}{\pi r}}A(\theta)\cos\left(r-\frac{\pi}{4}+\psi(\theta)\right)+o(r^{-1/2})
\end{align}
uniformly in $\theta$ as $r\to \infty$, where $A\in C(\bS^1)$ is not identically zero, and $\psi\in C(\{A\neq 0\})$. 
\end{cor}
\begin{proof}
Suppose, to the contrary, that $U$ satisfies \eqref{eq-limasympU}. Set
\[
H=\max_{\bS^1}|A|>0,
\]
choose $\theta_0$ such that $|A(\theta_0)|=H$, and let $I$ be the connected component of $\{|A(\theta)|>\frac{H}{2}\}$ containing $\theta_0$. If $I\neq \bS^1$, then 
\[
|A|=\frac{H}{2}\qquad \text{on }\partial I.
\]
For every sufficiently large integer $n$, define
\[
\Omega_n=\{(r,\theta):\theta\in I,|r-\frac{\pi}{4}+\psi(\theta)-2\pi n|<\frac{\pi}{2}\},
\]
and
\[
z_n=(2\pi n+\frac{\pi}{4}-\psi(\theta_0),\theta_0).
\]
By the periodicity and continuity of $\psi$, the sets $\Omega_n$ are well-defined disjoint bounded open subsets and $z_n\in \Omega_n$. Moreover,
\[
r=2\pi n+O(1)\qquad \text{uniformly on }\overline{\Omega_n}.
\]
On the boundary curves $r-\frac{\pi}{4}+\psi(\theta)=2\pi n\pm\frac{\pi}{2}$, the cosine vanishes. The remaining boundary lies over $\partial I$, where $|A|=H/2$. If $I=\bS^1$, there is no remaining boundary. Using $r=2\pi n+O(1)$ uniformly on $\overline{\Omega_n}$ in \eqref{eq-limasympU}, we obtain
\[
|U(z_n)|=\frac{H+o(1)}{\pi\sqrt{n}},\qquad \max_{\partial\Omega_n}|U|\leq \frac{H/2+o(1)}{\pi\sqrt{n}}.
\]
Thus, for every sufficiently large $n$, $|U(z_n)|>\max_{\partial\Omega_n}|U|$. This gives infinitely many pairwise disjoint regions, contradicting Proposition \ref{prop-finiteregions}.
\end{proof}

\section{Exclusion of spherical topology}\label{sec-7}

Throughout this section, $U$ is the limit in Proposition \ref{prop-limitU}, and $E,v,m_R$ are defined in \eqref{eq-defiEvmR}.

\subsection{Preliminary energy estimates}
An upper bound for the mean of $\log E$ does not by itself control large pointwise values of $E$. However, the oscillation estimates for $v$ give bounds on suitable circles.
\begin{lem}\label{lem-rhosphere}
For every $R\geq 1$, there exists $\rho\in (R,2R)$ such that
\[
\max_{|x|=\rho}E(x)\leq Ce^{m_{2R}}\leq \frac{C}{R^2}\int_{B_{2R}}Edx.
\]
\end{lem}
\begin{proof}
Proposition \ref{prop-estvR2} and a change of variables give
\[
\frac{1}{R^2}\int_{B_{2R}}|v-m_{2R}|dx+\frac{1}{R}\int_{B_{2R}}|\nabla_0v|dx\leq C.
\]
Averaging over $R<\rho<2R$ yields a radius $\rho\in (R,2R)$ such that
\[
\frac{1}{R}\int_{\partial B_{\rho}}|v-m_{2R}|d\ell+\int_{\partial B_{\rho}}|\nabla_0v|d\ell \leq C.
\]
We may also choose this circle to avoid the locally finite zero set of $E$. Thus
\[
\max_{\partial B_{\rho}}v\leq m_{2R}+\frac{1}{2\pi\rho}\int_{\partial B_{\rho}}|v-m_{2R}|d\ell+\int_{\partial B_{\rho}}|\nabla_0v|d\ell\leq m_{2R}+C.
\]
This is equivalent to the first inequality. For the second one, use Jensen's inequality, 
\[
e^{m_{2R}}\leq \frac{1}{|B_{2R}|}\int_{B_{2R}}e^vdx=\frac{1}{4\pi R^2}\int_{B_{2R}}Edx.
\]
\end{proof}

Between these circles, Proposition \ref{prop-finiteregions} prevents $|U|$ from forming infinitely many interior peaks, and interior gradient estimates then give control of the full energy.

\begin{prop}\label{prop-estEprelim}
For every $\epsilon>0$, there exists $C_{\epsilon}>0$ such that
\[
E(x)\leq C_{\epsilon}(1+|x|)^{\epsilon}.
\]
\end{prop}
\begin{proof}
Fix $\epsilon>0$. By Lemma \ref{lem-rhosphere} and \eqref{eq-upperboundmR}, for each integer $k\geq 0$, we may choose
\[
\rho_k\in (2^k,2^{k+1})
\]
such that
\[
\max_{|x|=\rho_k}E(x)\leq Ce^{m_{2^{k+1}}}\leq C_{\epsilon}2^{k\epsilon}.
\]
Consider the pairwise disjoint annuli
\[
\Omega_k=\{\rho_k<|x|<\rho_{k+1}\}.
\]
By Proposition \ref{prop-finiteregions}, at most $N$ of them contain a point $z$ satisfying $|U(z)|>\max_{\partial\Omega_k}|U|$. Consequently, for sufficiently large $k$ and every $x\in \Omega_k$,
\[
|U(x)|^2\leq \max_{\partial \Omega_k}|U|^2\leq \max_{\partial\Omega_k}E\leq C_{\epsilon}2^{(k+1)\epsilon}\leq C_{\epsilon}|x|^{\epsilon}.
\]
Enlarging the constant on the remaining bounded region gives
\[
|U(x)|^2\leq C_{\epsilon}(1+|x|)^{\epsilon}.
\]
Since $-\Delta_0U=U$, the interior gradient estimate on unit disks gives
\[
|\nabla_0U(x)|^2\leq C\sup_{y\in B_1(x)}|U(y)|^2\leq C_{\epsilon}\sup_{y\in B_1(x)}(1+|y|)^{\epsilon}\leq C_{\epsilon}(1+|x|)^{\epsilon}.
\]
Combining this with the bound for $|U|^2$ proves the assertion.
\end{proof}

\begin{prop}\label{prop-estnablaE}
For every $\epsilon>0$, there exists $C_{\epsilon}>0$ such that
\[
\int_{B_R}|\nabla_0E|^2dx\leq C_{\epsilon}R^{2\epsilon},\qquad \forall R\geq 1.
\]
\end{prop}
\begin{proof}
Fix $b>0$. Applying \eqref{eq-F'oscFS2} with $h(t)=e^{2t}\chi_{\{t\leq \log b\}}$ gives
\[
\int_{\{E\leq b\}\cap \{\nabla_0U\neq 0\}}|\nabla_0E|^2dx\leq \int_{\{\nabla_0U\neq 0\}}h(v)\frac{E}{|\nabla_0U|^2}|\nabla_0v|^2dx\leq C_0\int_{-\infty}^{\log b}e^{2t}dt=\frac{C_0}{2}b^2.
\]
Moreover,
\[
\nabla_0E=2U\nabla_0U+2\nabla_0^2U\nabla_0U=0\qquad \text{on }\{\nabla_0U=0\}.
\]
Thus the omitted critical set contributes nothing, proving
\begin{align}\label{eq-nablaE2}
\int_{\{E\leq b\}}|\nabla_0E|^2dx\leq \frac{C_0}{2}b^2.
\end{align}
By Proposition \ref{prop-estEprelim}, for every $R\geq 1$,
\[
B_R\subset \{E\leq C_{\epsilon}R^{\epsilon}\}.
\]
Applying \eqref{eq-nablaE2} with $b=C_{\epsilon}R^{\epsilon}$ yields
\[
\int_{B_R}|\nabla_0E|^2dx\leq C_{\epsilon}R^{2\epsilon}.
\]
\end{proof}

\subsection{Recovery and bounds for the angular coefficients}
By Lemma \ref{lem-Besselexpansion}, write
\[
U(r,\theta)=\sum_{m\in \bZ}c_mJ_m(r)e^{im\theta},\qquad c_{-m}=(-1)^m\overline{c_m}.
\]
The available estimates concern $E$, which is quadratic in $U$. They therefore give access first to products of the coefficients rather than to the coefficients individually. The following combinations are chosen because they can be extracted from the angular coefficients of the energy. For integers $m,j$, define
\begin{align}\label{eq-defi-H}
H_{m,j}=c_{m-4}c_j-2c_{m-2}c_{j-2}+c_mc_{j-4}.
\end{align}
The preliminary growth bound and the exclusion of plane waves ensure that these quadratic quantities still determine $c_m$ through finitely many choices of $j$. Their integral representation in terms of $E$ will then transfer the energy bounds to the coefficients.
\begin{prop}\label{prop-expressionthree}
There exist integers $j_1,\ldots,j_s$ and constants $\eta_1,\ldots,\eta_s\in \bC$ with $s\leq 3$, such that
\[
c_m=\sum_{\nu=1}^s\eta_{\nu}H_{m,j_{\nu}},\qquad \forall m\in \bZ.
\]
\end{prop}
\begin{proof}
Write $c=(c_m)_{m\in \bZ}$, and define the shift 
\[
(Sc)_m=c_{m-2}.
\]
Then by definition, $(H_{m,j})_{m\in \bZ}\in \mathrm{span}\{c,Sc,S^2c\}$. Suppose that $c$ does not belong to the span of $(H_{m,j})_{m\in \bZ}$. Then there is a complex-linear functional $\ell$ on $\mathrm{span}\{c,Sc,S^2c\}$ such that
\[
\ell(c)=1,\qquad \ell((H_{m,j})_{m\in \bZ})=0,\qquad \forall j\in \bZ.
\]
Set
\[
\alpha=\ell(Sc),\qquad \beta=\ell(S^2c).
\]
Then applying $\ell$ to \eqref{eq-defi-H} gives
\[
c_{j-4}-2\alpha c_{j-2}+\beta c_j=0,\qquad \forall j\in \bZ,
\]
or equivalently,
\[
S^2c-2\alpha Sc+\beta c=0.
\]
Applying $\ell$ once more yields
\[
2\beta-2\alpha^2=0.
\]
Thus
\[
(S-\alpha)^2c=0.
\]
Since $c\neq 0$ and $S$ is invertible, $\alpha\neq 0$. Taking complex conjugates of the recurrence and using $c_{-m}=(-1)^m\overline{c_m}$, we also obtain
\[
(S-\frac{1}{\bar\alpha})^2c=0.
\]
If $|\alpha|\neq 1$, combining the two equations gives
\[
(\alpha-\frac{1}{\bar\alpha})^2c=0.
\]
Therefore $|\alpha|=1$. Write $\alpha=e^{2i\phi}$ with $\phi\in \bR$. The recurrence implies that $e^{im\phi}c_m$ is affine in $m$ on each parity class. Together with $c_{-m}=(-1)^m\overline{c_m}$, this gives constants $A,B\in \bC$ such that
\[
c_m=e^{-im\phi}(A+(-1)^m\bar A+m(B-(-1)^m\bar B)).
\]
By \eqref{eq-Besselsumrelation},
\[
U(r,\theta)=2\Re((A+rB\cos(\theta-\phi))e^{ir\sin(\theta-\phi)}).
\]
On the ray $\theta=\phi$, we have
\[
E(r,\phi)=U(r,\phi)^2+|\partial_rU(r,\phi)|^2+\frac{1}{r^2}|\partial_{\theta}U(r,\phi)|^2\geq 4|A+rB|^2.
\]
Letting $r\to \infty$ and applying Proposition \ref{prop-estEprelim}, we obtain $B=0$. Thus
\[
U(r,\theta)=2\Re(Ae^{ir\sin(\theta-\phi)})
\]
is a plane wave, contrary to Corollary \ref{cor-notplane}. Therefore $c$ belongs to the span of $(H_{m,j})_{m\in \bZ}$. Since these elements lie in $\mathrm{span}\{c,Sc,S^2c\}$, at most three of them suffice.
\end{proof}

To relate $H_{m,j}$ to the angular coefficients of $E$, we first note that two indices in each product defining $H_{m,j}$ sum to $m+j-4$.

For $a=0,1,2$, cosine orthogonality gives
\[
\frac{2}{\pi}\sum_{p+q=m+j-4}\int_0^{\frac{\pi}{2}}c_pc_q\cos((p-q)t)\cos((m-j-4+4a)t)dt=c_{m-4+2a}c_{j-2a}.
\]
Only finitely many integrals in this sum are nonzero. Using the identity
\[
\cos((m-j-4)t)-2\cos((m-j)t)+\cos((m-j+4)t)=-4\sin^2(2t)\cos((m-j)t),
\]
we obtain
\begin{align}\label{eq-expressintegralH}
H_{m,j}=-\frac{8}{\pi}\sum_{p+q=m+j-4}\int_0^{\frac{\pi}{2}}\sin^2(2t)c_pc_q\cos((p-q)t)\cos((m-j)t)dt.
\end{align}
For the energy $E$, define its complex-valued angular coefficients by
\[
E_k(r)=\frac{1}{2\pi}\int_0^{2\pi}E(r,\theta)e^{-ik\theta}d\theta,\qquad k\in \bZ,r>0.
\]
\begin{prop}\label{prop-relationEk}
For every $r>0$,
\[
\sum_{k\in \bZ}\left|E_k'(r)-\frac{k}{r}E_k(r)\right|^2=\frac{1}{2\pi}\int_0^{2\pi}|\nabla_0E(r,\theta)|^2d\theta.
\]
\end{prop}
\begin{proof}
Since $E$ is real, $E_{-k}=\overline{E_k}$, and hence
\[
\sum_{k\in \bZ}\frac{k}{r}\frac{d}{dr}|E_k|^2=0.
\]
Parseval's identity therefore gives
\[\begin{aligned}
\sum_{k\in \bZ}\left|E_k'-\frac{k}{r}E_k\right|^2=&\sum_{k\in \bZ}\left(|E_k'|^2+\frac{k^2}{r^2}|E_k|^2\right)\\
=&\frac{1}{2\pi}\int_0^{2\pi}\left((\partial_rE)^2+\frac{1}{r^2}(\partial_{\theta}E)^2\right)d\theta\\
=&\frac{1}{2\pi}\int_0^{2\pi}|\nabla_0E|^2d\theta.
\end{aligned}\]
\end{proof}
The following proposition expresses $H_{m,j}$ in terms of these coefficients.
\begin{prop}\label{prop-expressionH}
Let $Z_{m,j}$ be the kernel defined by
\begin{align}\label{eq-defi-Z}
Z_{m,j}(r)=8\int_0^{\frac{\pi}{2}}J_{m+j-3}(2r\cos t)\sin t\cos^2t\cos((m-j)t)dt.
\end{align}
For every $m,j\in \bZ$,
\begin{align}\label{eq-relationHZ}
H_{m,j}=2\int_0^{\infty}\left(E_{m+j-4}'(r)-\frac{m+j-4}{r}E_{m+j-4}(r)\right)Z_{m,j}(r)rdr.
\end{align}
The integral is absolutely convergent.
\end{prop}
\begin{proof}
First suppose that the Bessel expansion of $U$ is finite. Since $-\Delta_0U=U$,
\[
\Delta_0(U^2)=2|\nabla_0U|^2-2U^2,
\]
and hence
\[
E=\frac{1}{2}(\Delta_0+4)U^2.
\]
So we have
\[\begin{aligned}
E_k(r)=&\frac{1}{4\pi}\int_0^{2\pi}(\partial_r^2+\frac{1}{r}\partial_r+\frac{1}{r^2}\partial_{\theta}^2+4)U^2(r,\theta)e^{-ik\theta}d\theta\\
=&\frac{1}{4\pi}(\partial_r^2+\frac{1}{r}\partial_r-\frac{k^2}{r^2}+4)\int_0^{2\pi}U^2(r,\theta)e^{-ik\theta}d\theta\\
=&\frac{1}{\pi}(\partial_r^2+\frac{1}{r}\partial_r-\frac{k^2}{r^2}+4)\sum_{p+q=k}c_pc_q\int_0^{\frac{\pi}{2}}J_k(2r\cos t)\cos((p-q)t)dt\\
=&\frac{4}{\pi}\sum_{p+q=k}c_pc_q\int_0^{\frac{\pi}{2}}J_k(2r\cos t)\sin^2t\cos((p-q)t)dt.
\end{aligned}\]
Here we use the product formula \eqref{eq-Besselproduct} in the third equality and the Bessel equation \eqref{eq-Besseleq} in the fourth equality. Therefore the recurrence formula \eqref{eq-Besselrecurrence} yields
\[\begin{aligned}
E_k'(r)-\frac{k}{r}E_k(r)=&\frac{4}{\pi}\sum_{p+q=k}c_pc_q\int_0^{\frac{\pi}{2}}(\partial_r-\frac{k}{r})J_k(2r\cos t)\sin^2t\cos((p-q)t)dt\\
=&-\frac{8}{\pi}\sum_{p+q=k}c_pc_q\int_0^{\frac{\pi}{2}}J_{k+1}(2r\cos t)\sin^2t\cos t\cos((p-q)t)dt.
\end{aligned}\]
Taking $k=m+j-4$, making the substitution $\rho=2\cos t$ and applying \eqref{eq-Besseldistance} and \eqref{eq-expressintegralH} gives
\[
H_{m,j}=2\int_0^{\infty}\left(E_k'(r)-\frac{k}{r}E_k(r)\right)Z_{m,j}(r)rdr.
\]
For a general expansion, set
\[
U_L=\sum_{|p|\leq L}c_pJ_p(r)e^{ip\theta},\qquad E^{(L)}=U_L^2+|\nabla_0U_L|^2,
\]
and denote the angular coefficients of $E^{(L)}$ by $E^{(L)}_p$. Fix $R\geq 1$. For sufficiently large $L$, the truncation contains the indices $m-4,m-2,m,j,j-2,j-4$, and the finite-expansion identity gives
\begin{align}\label{eq-diffHint}\begin{aligned}
H_{m,j}-&2\int_0^{\infty}\left(E_k'-\frac{k}{r}E_k\right)Z_{m,j}rdr\\
=&2\int_0^R((E^{(L)}_k-E_k)'-\frac{k}{r}(E^{(L)}_k-E_k))Z_{m,j}rdr\\
&+2\int_R^{\infty}\left((E^{(L)}_k)'-\frac{k}{r}E^{(L)}_k\right)Z_{m,j}rdr\\
&-2\int_R^{\infty}\left(E_k'-\frac{k}{r}E_k\right)Z_{m,j}rdr.
\end{aligned}\end{align}
For the first term, Lemma \ref{lem-Besselexpansion} gives $E^{(L)}\to E$ in $C^1(B_R)$. Since $Z_{m,j}$ is bounded near the origin,
\[
\left|2\int_0^R((E^{(L)}_k-E_k)'-\frac{k}{r}(E^{(L)}_k-E_k))Z_{m,j}rdr\right|\leq C_{R,m,j}\|E^{(L)}-E\|_{C^1(B_R)}\to 0\qquad \text{as }L\to\infty.
\]
For the second term, define the complex-valued angular coefficient
\[
(U_L^2)_k(r)=\frac{1}{2\pi}\int_0^{2\pi}U_L(r,\theta)^2e^{-ik\theta}d\theta.
\]
Angular orthogonality gives
\[
|(U_L^2)_k|\leq E_0(r),\qquad |\partial_r(U_L^2)_k|\leq E_0(r),\qquad\text{and}\qquad |E_k^{(L)}(r)|\leq E_0(r).
\]
Moreover,
\[
2E^{(L)}_k=(\partial_r^2+\frac{1}{r}\partial_r+4-\frac{k^2}{r^2})(U_L^2)_k.
\]
Together with the preceding bounds, this identity gives
\[
|\partial_r^2(U_L^2)_k|\leq C_kE_0(r),\qquad r\geq 1.
\]
Applying $\partial_r-\frac{k}{r}$ to the same identity and integrating by parts, we obtain from Lemma \ref{lem-estZmj}
\[\begin{aligned}
&\left|2\int_R^{\infty}\left((E^{(L)}_k)'-\frac{k}{r}E^{(L)}_k\right)Z_{m,j}rdr\right|\\
\leq&C_kRE_0(R)(|Z_{m,j}(R)|+|Z_{m,j}'(R)|)\\
&+C_k\int_R^{\infty}E_0(r)|(\partial_r^2+\frac{1}{r}\partial_r+4-\frac{(k+1)^2}{r^2})Z_{m,j}(r)|rdr\\
\leq&C_{m,j}E_0(R)R^{-1/2}+C_{m,j}\int_R^{\infty}E_0(r)r^{-3/2}dr.
\end{aligned}\]
Proposition \ref{prop-estEprelim} with $\epsilon=1/4$ then yields
\[
\left|2\int_R^{\infty}\left((E^{(L)}_k)'-\frac{k}{r}E^{(L)}_k\right)Z_{m,j}rdr\right|\leq C_{m,j}R^{-1/4}
\]
uniformly in $L$. 

For the third term, Proposition \ref{prop-relationEk}, Proposition \ref{prop-estnablaE} with $\epsilon=1/4$ and Lemma \ref{lem-estZmj} give
\[\begin{aligned}
\int_R^{2R}&\left|\left(E_k'-\frac{k}{r}E_k\right)Z_{m,j}\right|rdr\\
\leq&\frac{1}{\sqrt{2\pi}}\left(\int_{B_{2R}}|\nabla_0E|^2dx\right)^{1/2}\left(\int_R^{2R}|Z_{m,j}|^2rdr\right)^{1/2}\\
\leq&C_j(1+|m|)^2R^{1/4}R^{-1/2}=C_{m,j}R^{-1/4}.
\end{aligned}\]
Summing over dyadic intervals yields
\begin{align}\label{eq-sumtailEZr}
\int_R^{\infty}\left|\left(E_k'-\frac{k}{r}E_k\right)Z_{m,j}\right|rdr\leq C_j(1+|m|)^2\sum_{s=0}^{\infty}(2^sR)^{-1/4}\leq C_j(1+|m|)^2R^{-1/4}.
\end{align}
In particular, the integral in the assertion is absolutely convergent. Taking the limit superior as $L\to \infty$ in \eqref{eq-diffHint}, we conclude that
\[
\left|H_{m,j}-2\int_0^{\infty}\left(E_k'-\frac{k}{r}E_k\right)Z_{m,j}rdr\right|\leq C_{m,j}R^{-1/4}.
\]
Letting $R\to \infty$ proves the identity.
\end{proof}

\begin{prop}\label{prop-sumcm2}
For every $\epsilon>0$, there exists $C_{\epsilon}>0$ such that
\[
\sum_{|m|\leq M}|c_m|^2\leq C_{\epsilon}M^{\epsilon},\qquad M\geq 1.
\]
\end{prop}
\begin{proof}
Fix an integer $j$. Let $M,R\geq 1$, and set $k=m+j-4$. By Corollary \ref{cor-Z2rleq4} and Proposition \ref{prop-relationEk},
\[\begin{aligned}
\sum_{|m|\leq M}&\left|\int_0^R\left(E_k'-\frac{k}{r}E_k\right)Z_{m,j}rdr\right|^2\\
\leq&4\sum_{|m|\leq M}\int_0^R\left|E_k'-\frac{k}{r}E_k\right|^2rdr\\
\leq&\frac{2}{\pi}\int_{B_R}|\nabla_0E|^2dx\leq C_{\epsilon}R^{\epsilon/10},
\end{aligned}\]
where the last inequality follows from Proposition \ref{prop-estnablaE} with exponent $\epsilon/20$.

For the remaining integrals, we have already proved in \eqref{eq-sumtailEZr} that
\[
\sum_{|m|\leq M}\left|\int_R^{\infty}\left(E_k'-\frac{k}{r}E_k\right)Z_{m,j}rdr\right|^2\leq C_jR^{-1/2}\left(\sum_{|m|\leq M}(1+|m|)^4\right)\leq C_jM^5R^{-1/2}.
\]
Combining these estimates with Proposition \ref{prop-expressionH} and taking $R=M^{10}$, we obtain
\[\begin{aligned}
\sum_{|m|\leq M}|H_{m,j}|^2\leq C_{\epsilon}R^{\epsilon/10}+C_jM^5R^{-1/2}\leq C_{\epsilon,j}M^{\epsilon}.
\end{aligned}\]
Finally, Proposition \ref{prop-expressionthree} provides fixed integers $j_1,\ldots,j_s$ and constants $\eta_1,\ldots,\eta_s$, with $s\leq 3$. Consequently, the Cauchy-Schwarz inequality gives
\[
\sum_{|m|\leq M}|c_m|^2\leq (\sum_{\nu=1}^s|\eta_{\nu}|^2)\sum_{\nu=1}^s\sum_{|m|\leq M}|H_{m,j_{\nu}}|^2\leq C_{\epsilon}M^{\epsilon}.
\]
\end{proof}

\subsection{Energy decay and coefficient tails}
The estimate of Proposition \ref{prop-sumcm2} does not yet give the tail control needed for the uniform asymptotic expansion. Its first use is instead to improve the growth bound for $E$ to a decay estimate. The weighted energy inequality then gives decay of the exterior integral of $|\nabla_0E|^2$, and the same integral representation of $H_{m,j}$ converts this stronger information into coefficient tail bounds.
\begin{prop}\label{prop-E-1bound}
For every $\epsilon>0$, there exists $C_{\epsilon}>0$ such that
\[
E(x)\leq C_{\epsilon}(1+|x|)^{-1+\epsilon}.
\]
\end{prop}
\begin{proof}
It suffices to consider $0<\epsilon<1$. By Lemma \ref{lem-rhosphere} and the annular argument in the proof of Proposition \ref{prop-estEprelim}, it suffices to prove
\begin{align}\label{eq-intBRE}
\int_{B_R}Edx\leq C_{\epsilon}R^{1+\epsilon}.
\end{align}
The recurrence formulas \eqref{eq-Besselrecurrence} imply
\[
J_m'=\frac{J_{m-1}-J_{m+1}}{2},\qquad \frac{m}{r}J_m=\frac{J_{m-1}+J_{m+1}}{2}.
\]
Combining these identities with Parseval's identity gives
\[
\int_{B_R}Edx=2\pi\sum_{m\in \bZ}|c_m|^2\int_0^R\left(J_m(r)^2+\frac{J_{m-1}(r)^2+J_{m+1}(r)^2}{2}\right)rdr.
\]
For any $M\geq 1$, by Corollary \ref{cor-intJ2r} and Proposition \ref{prop-sumcm2},
\begin{align}\label{eq-sumcm2inthead}
\sum_{|m|\leq M}|c_m|^2\int_0^R\left(J_m(r)^2+\frac{J_{m-1}(r)^2+J_{m+1}(r)^2}{2}\right)rdr\leq C_{\epsilon}RM^{\epsilon}.
\end{align}
On the other hand, applying Parseval's identity to the generating formulas \eqref{eq-Besselsumrelation} and using $J_{-m}^2=J_m^2$, we have
\[
\sum_{m\in \bZ}J_m(r)^2=1,\qquad \sum_{m\in \bZ}mJ_m(r)^2=0,\qquad \sum_{m\in \bZ}m^2J_m(r)^2=\frac{r^2}{2}.
\]
Therefore
\[
\sum_{m\in \bZ}m^2\int_0^R\left(J_m(r)^2+\frac{J_{m-1}(r)^2+J_{m+1}(r)^2}{2}\right)rdr=\frac{R^4}{4}+\frac{R^2}{2}.
\]
So again by Proposition \ref{prop-sumcm2},
\begin{align}\label{eq-sumcm2inttail}\begin{aligned}
\sum_{|m|>M}&|c_m|^2\int_0^R\left(J_m(r)^2+\frac{J_{m-1}(r)^2+J_{m+1}(r)^2}{2}\right)rdr\\
\leq& C_{\epsilon}\sum_{|m|>M}|m|^{\epsilon}\int_0^R\left(J_m(r)^2+\frac{J_{m-1}(r)^2+J_{m+1}(r)^2}{2}\right)rdr\\
\leq& C_{\epsilon}M^{\epsilon-2}\sum_{|m|>M}m^2\int_0^R\left(J_m(r)^2+\frac{J_{m-1}(r)^2+J_{m+1}(r)^2}{2}\right)rdr\\
\leq& C_{\epsilon}M^{\epsilon-2}R^4.
\end{aligned}\end{align}
Combining \eqref{eq-sumcm2inthead} and \eqref{eq-sumcm2inttail} with $M=R^2$ and replacing $\epsilon$ by $\epsilon/2$, we conclude \eqref{eq-intBRE}.
\end{proof}

\begin{cor}\label{cor-intnablaE2}
For every $0<\epsilon<1$, there exists $C_{\epsilon}>0$ such that
\[
\int_{|x|>R}|\nabla_0E|^2dx\leq C_{\epsilon}R^{-2+2\epsilon},\qquad R\geq 1.
\]
In particular, $\nabla_0E\in L^2(\bR^2)$.
\end{cor}
\begin{proof}
We apply \eqref{eq-nablaE2} with $b=C_{\epsilon}R^{-1+\epsilon}$. By Proposition \ref{prop-E-1bound},
\[
\{|x|>R\}\subset \{E\leq C_{\epsilon}R^{-1+\epsilon}\}.
\]
Consequently,
\[
\int_{|x|>R}|\nabla_0E|^2dx\leq \int_{\{E\leq C_{\epsilon}R^{-1+\epsilon}\}}|\nabla_0E|^2dx\leq \frac{C_0}{2}(C_{\epsilon}R^{-1+\epsilon})^2\leq C_{\epsilon}R^{-2+2\epsilon}.
\]
\end{proof}

\begin{prop}\label{prop-sumcm2cm}
For every $\epsilon>0$, there exists $C_{\epsilon}>0$ such that
\[
\sum_{|m|>M}|c_m|^2\leq C_{\epsilon}M^{-2+2\epsilon},\qquad M\geq 1.
\]
Hence
\[
\sum_{|m|>M}|c_m|\leq C_{\epsilon}M^{-1/2+\epsilon},\qquad M\geq 1.
\]
\end{prop}
\begin{proof}
It suffices to consider $0<\epsilon<1/2$. Fix an integer $j$, and set $k=m+j-4$. We first estimate
\[
\sum_{|m|>M}|H_{m,j}|^2.
\]
Take $M$ sufficiently large depending on $j$, and put $R=\frac{M}{8}$. Then $R\geq 1$, and for $|m|>M$ and $0\leq r\leq R$,
\[
|m+j-3|\geq \frac{|m|}{2},\qquad 2r\leq \frac{M}{4}\leq \frac{|m+j-3|}{2}.
\]
Lemma \ref{lem-JmCm2} and the definition \eqref{eq-defi-Z} therefore give
\[
|Z_{m,j}(r)|\leq \frac{8C}{(m+j-3)^2}\int_0^{\pi/2}\sin t\cos^2tdt\leq \frac{C_j}{m^2}.
\]
Hence
\[
\int_0^R|Z_{m,j}(r)|^2rdr\leq \frac{C_jR^2}{M^4},\qquad \forall |m|>M.
\]
By the Cauchy-Schwarz inequality and Propositions \ref{prop-relationEk} and \ref{prop-estnablaE},
\[
\sum_{|m|>M}\left|\int_0^R\left(E_k'-\frac{k}{r}E_k\right)Z_{m,j}rdr\right|^2\leq\frac{C_jR^2}{M^4}\int_{B_R}|\nabla_0E|^2dx\leq \frac{C_{\epsilon,j}R^{2+2\epsilon}}{M^4}.
\]
For the remaining integrals, the Cauchy-Schwarz inequality, Corollary \ref{cor-Z2rleq4}, Proposition \ref{prop-relationEk} and Corollary \ref{cor-intnablaE2} give
\[
\sum_{|m|>M}\left|\int_R^{\infty}\left(E_k'-\frac{k}{r}E_k\right)Z_{m,j}rdr\right|^2\leq\frac{2}{\pi}\int_{|x|>R}|\nabla_0E|^2dx\leq C_{\epsilon}R^{-2+2\epsilon}.
\]
Splitting the integral in \eqref{eq-relationHZ} at $R$ and combining these estimates, we obtain
\[
\sum_{|m|>M}|H_{m,j}|^2\leq C_{\epsilon,j}M^{-2+2\epsilon}.
\]
Proposition \ref{prop-expressionthree} now gives the asserted square-sum estimate, by the same argument used in the proof of Proposition \ref{prop-sumcm2}. Finally, applying the Cauchy-Schwarz inequality on each block $2^{\ell}M<|m|\leq 2^{\ell+1}M$, we obtain
\[\begin{aligned}
\sum_{|m|>M}|c_m|=&\sum_{\ell=0}^{\infty}\sum_{2^{\ell}M<|m|\leq 2^{\ell+1}M}|c_m|\\
\leq&C\sum_{\ell=0}^{\infty}(2^{\ell}M)^{1/2}\left(\sum_{|m|>2^{\ell}M}|c_m|^2\right)^{1/2}\\
\leq&C_{\epsilon}\sum_{\ell=0}^{\infty}(2^{\ell}M)^{-1/2+\epsilon}\leq C_{\epsilon}M^{-1/2+\epsilon}.
\end{aligned}\]
\end{proof}

\subsection{Uniform asymptotics}
For any finite collection of angular modes, the asymptotic formula in Lemma \ref{lem-Besselasymp} gives the required oscillation. Passing to the full expansion requires control of the omitted modes at the scale $r^{-1/2}$, since the fixed-order error bounds depend on the order. The coefficient tail estimates provide this control and allow the asymptotics to pass to $U$, uniformly in $\theta$.
\begin{prop}\label{prop-uniformasymp}
There exist $A\in C(\bS^1)$, not identically zero, and $\psi\in C(\{A\neq 0\})$ such that
\[
U(r,\theta)=\sqrt{\frac{2}{\pi r}}A(\theta)\cos(r-\frac{\pi}{4}+\psi(\theta))+o(r^{-1/2})
\]
uniformly in $\theta$ as $r\to \infty$.
\end{prop}
\begin{proof}
By Proposition \ref{prop-sumcm2cm}, the complex-valued series
\[
\cA(\theta):=\sum_{m\in \bZ}(-i)^mc_me^{im\theta}
\]
converges absolutely and uniformly, and is not identically zero unless $U\equiv 0$. Thus $\cA\in C(\bS^1)$. Moreover,
\[
\overline{\cA(\theta)}=\sum_{m\in \bZ}i^mc_me^{im\theta}=\cA(\theta+\pi).
\]
Fix $0<\epsilon<1/2$ and $M\geq 1$. For $r>2M$, we estimate the tail of the Bessel expansion by splitting at $|m|=r/2$. Corollary \ref{cor-sqrttJmr} and Proposition \ref{prop-sumcm2cm} imply
\[\begin{aligned}
\sqrt{r}\left|\sum_{|m|>M}c_mJ_m(r)e^{im\theta}\right|\leq &C\sum_{M<|m|\leq r/2}|c_m|+\sqrt{r}\left(\sum_{|m|>r/2}|c_m|^2\right)^{1/2}\left(\sum_{|m|>r/2}J_m(r)^2\right)^{1/2}\\
\leq&C_{\epsilon}M^{-1/2+\epsilon}+C_{\epsilon}r^{-1/2+\epsilon}\leq C_{\epsilon}M^{-1/2+\epsilon},
\end{aligned}\]
uniformly in $\theta$. For each fixed $M$, the asymptotic formula \eqref{eq-asympJm} yields
\[\begin{aligned}
\sqrt{r}\sum_{|m|\leq M}c_mJ_m(r)e^{im\theta}=&\sqrt{\frac{2}{\pi}}\sum_{|m|\leq M}c_me^{im\theta}\cos\left(r-\frac{\pi}{4}-\frac{m\pi}{2}\right)+O_M(r^{-1/2})\\
=&\sqrt{\frac{2}{\pi}}\Re\left(e^{i(r-\pi/4)}\sum_{|m|\leq M}(-i)^mc_me^{im\theta}\right)+O_M(r^{-1/2}).
\end{aligned}\]
Combining these estimates with Proposition \ref{prop-sumcm2cm} gives, for $r>2M$,
\[
\left|\sqrt{r}U(r,\theta)-\sqrt{\frac{2}{\pi}}\Re(e^{i(r-\pi/4)}\cA(\theta))\right|\leq C_{\epsilon}M^{-1/2+\epsilon}+O_M(r^{-1/2}).
\]
Letting first $r\to \infty$ and then $M\to \infty$ proves
\[
U(r,\theta)=\sqrt{\frac{2}{\pi r}}\Re(e^{i(r-\pi/4)}\cA(\theta))+o(r^{-1/2})
\]
uniformly in $\theta$. Set $A(\theta)=|\cA(\theta)|$. The identity $\cA(\theta+\pi)=\overline{\cA(\theta)}$ ensures that a continuous argument $\psi(\theta)$ can be chosen on $\{A\neq 0\}$. Thus
\[
\cA(\theta)=A(\theta)e^{i\psi(\theta)}.
\]
Taking real parts gives the asserted expansion.
\end{proof}

\begin{proof}[Proof of Theorem \ref{thm-main2}]
Suppose that the conclusion fails. After passing to a subsequence, we may choose an integer $N$ such that
\[
\#\Crit(u_j)\leq N\qquad \forall j.
\]
The construction in Section \ref{sec-6} yields the nonzero planar limit $U$ of Proposition \ref{prop-limitU}, which is not a plane wave by Corollary \ref{cor-notplane}. Proposition \ref{prop-uniformasymp} gives a uniform asymptotic expansion of the form \eqref{eq-limasympU}, contradicting Corollary \ref{cor-limasympU}. This proves the theorem.
\end{proof}

\appendix

\section{Bessel functions and tensor estimates}
This appendix collects the Bessel formulas, radial estimates, and local tensor estimates used in the proofs.
\subsection{Bessel identities and radial estimates}
For each integer $m\geq 0$, define the Bessel function of the first kind of order $m$ by
\[
J_m(r)=\sum_{q=0}^{\infty}\frac{(-1)^q(r/2)^{2q+m}}{q!(q+m)!},
\]
and set
\[
J_{-m}=(-1)^mJ_m.
\]
The following basic facts can be found in \cite[Section 6]{And98}. For $r>0$, $J_m$ satisfies the differential equation
\begin{align}\label{eq-Besseleq}
J_m''+\frac{1}{r}J_m'+(1-\frac{m^2}{r^2})J_m=0,
\end{align}
and the recurrence relations
\begin{align}\label{eq-Besselrecurrence}
J_m'-\frac{m}{r}J_m=-J_{m+1},\qquad J_m'+\frac{m}{r}J_m=J_{m-1}.
\end{align}
For $m\geq 0$, its behavior near the origin is given by
\begin{align}\label{eq-Besselasy}
J_m(r)=\frac{r^m}{2^mm!}+O_m(r^{m+2}),\qquad J_m'(r)=\frac{mr^{m-1}}{2^mm!}+O_m(r^{m+1})\qquad \text{as }r\to 0.
\end{align}
The generating function and its derivative with respect to $\phi$ give the identities
\begin{align}\label{eq-Besselsumrelation}
\sum_{m\in \bZ}J_m(r)e^{im\phi}=e^{ir\sin\phi},\qquad \sum_{m\in \bZ}mJ_m(r)e^{im\phi}=r\cos\phi e^{ir\sin\phi}.
\end{align}
We also have the product formula
\begin{align}\label{eq-Besselproduct}
J_p(r)J_q(r)=\frac{2}{\pi}\int_0^{\frac{\pi}{2}}J_{p+q}(2r\cos t)\cos((p-q)t)dt,\qquad p,q\in \bZ.
\end{align}
The addition formula is
\begin{align}\label{eq-Besseladdition}
J_0(r\sqrt{a^2+b^2-2ab\cos\theta})=\sum_{k\in \bZ}J_k(ar)J_k(br)e^{ik\theta},\qquad a,b>0.
\end{align}

\begin{lem}\label{lem-Besselasymp}
For $m\in \bZ$, as $r\to\infty$,
\begin{align}\label{eq-asympJm}
J_m(r)=\sqrt{\frac{2}{\pi r}}\cos\left(r-\frac{\pi}{4}-\frac{m\pi}{2}\right)+O_m(r^{-1}).
\end{align}
\end{lem}
\begin{proof}
Taking the $m$-th angular coefficient in the generating formula \eqref{eq-Besselsumrelation}, we obtain
\begin{align}\label{eq-Besselintegralrep}\begin{aligned}
J_m(r)=&\frac{1}{2\pi}\int_{-\pi}^{\pi}e^{i(r\sin t-mt)}dt=\frac{1}{2\pi}\int_{-\pi}^{\pi}\cos(r\sin t-mt)dt\\
=&\frac{1}{\pi}\int_0^{\pi}\cos(r\sin t-mt)dt=\frac{1}{\pi}\int_{-\pi/2}^{\pi/2}\cos(r\cos t-\frac{m\pi}{2}-mt)dt\\
=&\frac{1}{\pi}\int_{-\pi/2}^{\pi/2}\cos(r\cos t-\frac{m\pi}{2})\cos(mt)dt=\frac{2}{\pi}\int_0^{\pi/2}\cos(r\cos t-\frac{m\pi}{2})\cos(mt)dt.
\end{aligned}\end{align}
The quotient
\[
\frac{\cos(mt)-\cos(t/2)}{\sin t}
\]
extends smoothly to $[0,\pi/2]$ and vanishes at zero. Integration by parts gives
\[\begin{aligned}
\int_0^{\pi/2}&(\cos(mt)-\cos(t/2))\cos(r\cos t-\frac{m\pi}{2})dt\\
=&-\frac{1}{r}\left[\frac{\cos(mt)-\cos(t/2)}{\sin t}\sin(r\cos t-\frac{m\pi}{2})\right]_0^{\pi/2}\\
&+\frac{1}{r}\int_0^{\pi/2}\left(\frac{\cos(mt)-\cos(t/2)}{\sin t}\right)'\sin(r\cos t-\frac{m\pi}{2})dt\\
=&O_m(r^{-1}).
\end{aligned}\]
Consequently, substituting $s=2\sin(t/2)$, we have
\[\begin{aligned}
J_m(r)=&\frac{2}{\pi}\int_0^{\pi/2}\cos(r\cos t-\frac{m\pi}{2})\cos\frac{t}{2}dt+O_m(r^{-1})\\
=&\frac{2}{\pi}\int_0^{\sqrt{2}}\cos(r-\frac{m\pi}{2}-\frac{rs^2}{2})ds+O_m(r^{-1}).
\end{aligned}\]
Note that
\[\begin{aligned}
&\left|\int_{\sqrt{2}}^{\infty}\cos(r-\frac{m\pi}{2}-\frac{rs^2}{2})ds\right|\\
=&\left|-\frac{1}{r}\left[\frac{\sin(r-\frac{m\pi}{2}-\frac{rs^2}{2})}{s}\right]_{\sqrt{2}}^{\infty}-\frac{1}{r}\int_{\sqrt{2}}^{\infty}\frac{\sin(r-\frac{m\pi}{2}-\frac{rs^2}{2})}{s^2}ds\right|\\
\leq&\frac{1}{\sqrt{2}r}+\frac{1}{r}\int_{\sqrt{2}}^{\infty}\frac{1}{s^2}ds=\frac{\sqrt{2}}{r}=O(r^{-1}).
\end{aligned}\]
We therefore have
\[\begin{aligned}
J_m(r)=&\frac{2}{\pi}\int_0^{\infty}\cos(r-\frac{m\pi}{2}-\frac{rs^2}{2})ds+O_m(r^{-1})\\
=&\frac{2}{\pi}\cos(r-\frac{m\pi}{2})\int_0^{\infty}\cos\frac{rs^2}{2}ds+\frac{2}{\pi}\sin(r-\frac{m\pi}{2})\int_0^{\infty}\sin\frac{rs^2}{2}ds+O_m(r^{-1})\\
=&\sqrt{\frac{2}{\pi r}}\cos(r-\frac{\pi}{4}-\frac{m\pi}{2})+O_m(r^{-1}),
\end{aligned}\]
where we use the fact that
\[
\int_0^{\infty}\cos\frac{rs^2}{2}ds=\int_0^{\infty}\sin\frac{rs^2}{2}ds=\frac{\sqrt{\pi}}{2\sqrt{r}}.
\]
\end{proof}

\begin{cor}\label{cor-Besselorderest}
For $m\in \bZ$ and $r>0$, we have
\[
|J_m(r)|\leq C(1+|m|)r^{-1/2},\qquad \text{and}\qquad |J_m'(r)|\leq C(1+|m|)r^{-1/2}.
\]
\end{cor}
\begin{proof}
The integral representation \eqref{eq-Besselintegralrep} gives $|J_m(r)|\leq 1$. For $m\geq 2$, the recurrence formulas \eqref{eq-Besselrecurrence} imply
\[
|J_m(r)|=|-J_{m-2}(r)+\frac{2(m-1)}{r}J_{m-1}(r)|\leq |J_{m-2}(r)|+\frac{2(m-1)}{r}.
\]
Iterating this inequality and applying Lemma \ref{lem-Besselasymp} to $J_0,J_1$ yields
\[
|J_m(r)|\leq Cr^{-1/2}+\frac{m^2}{2}r^{-1}.
\]
Combining this with $|J_m(r)|\leq 1$, separately for $r\leq (1+m)^2$ and $r>(1+m)^2$, gives
\[
|J_m(r)|\leq C(1+m)r^{-1/2}.
\]
The estimate for negative integers follows from $J_{-m}=(-1)^mJ_m$. The derivative estimate follows from $2J_m'=J_{m-1}-J_{m+1}$ as well.
\end{proof}

\begin{cor}\label{cor-intJ2r}
For $m\in \bZ$ and $R>0$, we have
\[
\int_0^RJ_m(r)^2rdr\leq CR.
\]
\end{cor}
\begin{proof}
Since $J_{-m}^2=J_m^2$, it suffices to consider $m\geq 0$. For $m\geq 2$, the recurrence formulas \eqref{eq-Besselrecurrence} give
\[
(J_m^2(r)-J_{m-2}^2(r))r=-2(m-1)(J_{m-1}^2(r))'.
\]
Since $J_{m-1}(0)=0$ for $m\geq 2$, integration over $(0,R)$ gives
\[
\int_0^RJ_m^2(r)rdr=\int_0^RJ_{m-2}^2(r)rdr-2(m-1)J_{m-1}(R)^2\leq \int_0^RJ_{m-2}^2(r)rdr.
\]
Iterating this inequality and applying Corollary \ref{cor-Besselorderest} to $J_0$ and $J_1$, we obtain
\[
\int_0^RJ_m(r)^2rdr\leq \max\{\int_0^RJ_0(r)^2rdr,\int_0^RJ_1(r)^2rdr\}\leq CR.
\]
\end{proof}

\begin{cor}\label{cor-sqrttJmr}
There exists a constant $C>0$ such that
\[
\sqrt{r}|J_m(r)|\leq C,\qquad m\in \bZ,\qquad r\geq 2|m|.
\]
\end{cor}
\begin{proof}
Since $J_{-m}=(-1)^mJ_m$, it suffices to consider $m\geq 0$.
By the Bessel equation \eqref{eq-Besseleq}, we have
\[
\frac{d}{dr}(r^2J_m'(r)^2+(r^2-m^2)J_m(r)^2)=2rJ_m(r)^2.
\]
Integrating over $(0,r)$ and using the asymptotic formulas \eqref{eq-Besselasy} to eliminate the boundary term at zero, we obtain
\[
r^2J_m'(r)^2+(r^2-m^2)J_m(r)^2=2\int_0^rJ_m(s)^2sds.
\]
Combining Corollary \ref{cor-intJ2r} with $r\geq 2|m|$, we obtain
\[
\frac{3}{4}r^2J_m(r)^2\leq r^2J_m'(r)^2+(r^2-m^2)J_m(r)^2=2\int_0^rJ_m(s)^2sds\leq Cr.
\]
Hence
\[
\sqrt{r}|J_m(r)|\leq C.
\]
\end{proof}

\begin{lem}\label{lem-Besselisometry}
For $k\in \bZ$ and complex-valued $f\in C_c^{\infty}((0,\infty))$, define
\[
(B_kf)(r)=\int_0^{\infty}J_k(r\rho)f(\rho)\rho d\rho.
\]
Then $B_k$ extends uniquely to a linear isometry on $L^2((0,\infty),\rho d\rho)$, and
\begin{align}\label{eq-Besselisometry}
\int_0^{\infty}|(B_kf)(r)|^2rdr=\int_0^{\infty}|f(r)|^2rdr.
\end{align}
\end{lem}
\begin{proof}
Fix $k\in \bZ$ and $f\in C_c^{\infty}((0,\infty))$. For $\epsilon>0$ and $c\geq 0$, termwise integration of the defining series gives
\[
\int_0^{\infty}e^{-\epsilon r^2}J_0(cr)rdr=\sum_{n=0}^{\infty}\frac{(-1)^n(c/2)^{2n}}{(n!)^2}\int_0^{\infty}e^{-\epsilon r^2}r^{2n+1}dr=\frac{1}{2\epsilon}\sum_{n=0}^{\infty}\frac{(-c^2/(4\epsilon))^n}{n!}=\frac{1}{2\epsilon}e^{-c^2/(4\epsilon)}.
\]
Applying the addition formula \eqref{eq-Besseladdition} and taking its $k$-th angular coefficient, we obtain
\[\begin{aligned}
K_{\epsilon}(a,b):=&\int_0^{\infty}e^{-\epsilon r^2}J_k(ar)J_k(br)rdr\\
=&\frac{1}{4\pi \epsilon}\int_{-\pi}^{\pi}e^{-(a^2+b^2-2ab\cos\theta)/(4\epsilon)}e^{-ik\theta}d\theta\\
=&\frac{e^{-(a-b)^2/(4\epsilon)}}{4\pi\epsilon}\int_{-\pi}^{\pi}e^{-ab(1-\cos\theta)/(2\epsilon)}e^{-ik\theta}d\theta.
\end{aligned}\]
Let $a,b$ range over a fixed compact interval contained in $(0,\infty)$. Substituting $\theta=\sqrt{\epsilon}s$, we have
\[
\epsilon^{-1/2}\int_{-\pi}^{\pi}e^{-ab(1-\cos\theta)/(2\epsilon)}e^{-ik\theta}d\theta =\int_{-\pi/\sqrt{\epsilon}}^{\pi/\sqrt{\epsilon}}e^{-ab(1-\cos(\sqrt{\epsilon}s))/(2\epsilon)}e^{-ik\sqrt{\epsilon}s}ds\to\int_{\bR}e^{-abs^2/4}ds=\frac{2\sqrt{\pi}}{\sqrt{ab}}.
\]
The convergence is uniform for $a,b$ in this interval, since $1-\cos\theta\geq \frac{2\theta^2}{\pi^2}$ for $|\theta|\leq \pi$ provides an integrable Gaussian majorant after rescaling. Consequently,
\[
K_{\epsilon}(a,b)=\frac{e^{-(a-b)^2/(4\epsilon)}}{\sqrt{4\pi\epsilon ab}}(1+o(1))
\]
uniformly for $a,b$ in this interval. By Fubini's theorem,
\[\begin{aligned}
\int_0^{\infty}e^{-\epsilon r^2}|(B_kf)(r)|^2rdr=&\int_0^{\infty}\int_0^{\infty}f(a)\overline{f(b)}abK_{\epsilon}(a,b)dadb\\
=&\int_0^{\infty}\int_0^{\infty}f(a)\overline{f(b)}\sqrt{ab}\frac{e^{-(a-b)^2/(4\epsilon)}}{\sqrt{4\pi \epsilon}}dadb+o(1).
\end{aligned}\]
Substituting $b=a+2\sqrt{\epsilon}s$ and applying the dominated convergence theorem gives
\[
\lim_{\epsilon\to 0}\int_0^{\infty}e^{-\epsilon r^2}|(B_kf)(r)|^2rdr=\frac{1}{\sqrt{\pi}}\int_0^{\infty}|f(r)|^2rdr\int_{\bR}e^{-s^2}ds=\int_0^{\infty}|f(r)|^2rdr.
\]
The monotone convergence theorem then yields the identity. Density gives the unique isometric extension of $B_k$ to a complex-linear isometry on $L^2((0,\infty),\rho d\rho)$.
\end{proof}

Since $J_k$ is real-valued, polarizing \eqref{eq-Besselisometry} and replacing $h$ by $\bar h$, we obtain
\begin{cor}\label{cor-Besselinnerproduct}
For every $k\in \bZ$ and all complex-valued $f,h\in L^2((0,\infty),\rho d\rho)$,
\begin{align}\label{eq-Besseldistance}
\int_0^{\infty}(B_kf)(r)(B_kh)(r)rdr=\int_0^{\infty}f(r)h(r)rdr.
\end{align}
\end{cor}

\begin{cor}\label{cor-Z2rleq4}
For the kernels $Z_{m,j}$ defined in \eqref{eq-defi-Z},
\[
\int_0^{\infty}|Z_{m,j}(r)|^2rdr\leq 4.
\]
\end{cor}
\begin{proof}
By Lemma \ref{lem-Besselisometry} and the substitution $\rho=2\cos t$,
\[
\int_0^{\infty}|Z_{m,j}(r)|^2rdr=16\int_0^{\pi/2}\sin t\cos^3t\cos^2((m-j)t)dt\leq 4.
\]
\end{proof}

\begin{lem}\label{lem-estZmj}
For every $m\in \bZ$ and $r\geq 1$, we have
\begin{align}\label{eq-estZmjZ'mj}
|Z_{m,j}(r)|\leq C_j(1+|m|)^2r^{-3/2},\qquad |Z_{m,j}'(r)|\leq C_j(1+|m|)^2r^{-3/2},
\end{align}
and
\begin{align}\label{eq-esttildeZ}
|(\partial_r^2+\frac{1}{r}\partial_r+4-\frac{(m+j-3)^2}{r^2})Z_{m,j}|\leq C_j(1+|m|)^3r^{-5/2}.
\end{align}
\end{lem}
\begin{proof}
The recurrence formulas \eqref{eq-Besselrecurrence} give
\[
\frac{d}{dt}J_{m+j-2}(2r\cos t)=-2r\sin tJ_{m+j-3}(2r\cos t)+(m+j-2)\tan tJ_{m+j-2}(2r\cos t).
\]
Substituting into the definition of $Z_{m,j}$ and integrating by parts, we obtain
\begin{align}\label{eq-rZmjr}\begin{aligned}
r&Z_{m,j}(r)=-4[\cos^2t\cos((m-j)t)J_{m+j-2}(2r\cos t)]|_0^{\pi/2}\\
&+4\int_0^{\pi/2}\left(\frac{d}{dt}(\cos^2t\cos((m-j)t))+(m+j-2)\sin t\cos t\cos((m-j)t)\right)J_{m+j-2}(2r\cos t)dt\\
=&4J_{m+j-2}(2r)\\
&+4\int_0^{\pi/2}((m+j-4)\sin t\cos t\cos((m-j)t)-(m-j)\cos^2t\sin((m-j)t))J_{m+j-2}(2r\cos t)dt.
\end{aligned}\end{align}
Combining this identity with Corollary \ref{cor-Besselorderest} yields $|rZ_{m,j}(r)|\leq C_j(1+|m|)^2r^{-1/2}$. Differentiating \eqref{eq-rZmjr} with respect to $r$, we similarly obtain $|rZ_{m,j}'(r)+Z_{m,j}(r)|\leq C_j(1+|m|)^2r^{-1/2}$. These estimates prove \eqref{eq-estZmjZ'mj}. For the remaining estimate, the Bessel equation gives
\[
(\partial_r^2+\frac{1}{r}\partial_r+4-\frac{(m+j-3)^2}{r^2})J_{m+j-3}(2r\cos t)=4\sin^2tJ_{m+j-3}(2r\cos t).
\]
Integrating by parts twice and applying Corollary \ref{cor-Besselorderest} as above, we obtain\[
\left|r^2(\partial_r^2+\frac{1}{r}\partial_r+4-\frac{(m+j-3)^2}{r^2})Z_{m,j}\right|\leq C_j(1+|m|)^3r^{-1/2},
\]
which proves \eqref{eq-esttildeZ}.
\end{proof}

\begin{lem}\label{lem-JmCm2}
There exists a constant $C>0$ such that
\[
|J_m(r)|\leq \frac{C}{m^2},\qquad m\in \bZ\setminus\{0\},\qquad 0\leq r\leq \frac{|m|}{2}.
\]
\end{lem}
\begin{proof}
Since $J_{-m}=(-1)^mJ_m$, it suffices to consider $m\geq 1$. For $0\leq r\leq \frac{m}{2}$, we have 
\[
|r\cos t-m|\geq m-r\geq \frac{m}{2}.
\] 
Integrating the integral representation in Lemma \ref{lem-Besselasymp} by parts twice gives
\[
J_m(r)=\frac{1}{2\pi}\int_{-\pi}^{\pi}\cos(r\sin t-mt)\left(-\frac{r\cos t}{(r\cos t-m)^3}-\frac{3r^2\sin^2t}{(r\cos t-m)^4}\right)dt.
\]
Consequently,
\[
|J_m(r)|\leq \frac{r}{(m-r)^3}+\frac{3r^2}{(m-r)^4}\leq \frac{16}{m^2}.
\]
This proves the assertion.
\end{proof}

\subsection{Bessel expansions of Helmholtz solutions}
\begin{lem}\label{lem-Besselexpansion}
Let $U\in C^{\infty}(\bR^2)$ be real-valued and satisfy
\[
-\Delta_0U=U.
\]
Then there is a unique sequence $(c_m)_{m\in \bZ}\subset \bC$ satisfying
\[
c_{-m}=(-1)^m\overline{c_m}
\]
such that
\[
U(r,\theta)=\sum_{m\in \bZ}c_mJ_m(r)e^{im\theta},
\]
where the series converges in $C^{\infty}_{\loc}(\bR^2)$.
\end{lem}
\begin{proof}
For $m\in \bZ$, define the complex-valued function
\[
f_m(r)=\frac{1}{2\pi}\int_0^{2\pi}U(r,\theta)e^{-im\theta}d\theta,\qquad r>0.
\]
Writing the equation for $U$ in polar coordinates and integrating by parts gives
\[
f_m''+\frac{1}{r}f_m'+(1-\frac{m^2}{r^2})f_m=0.
\]
Since $f_m$ and $J_m$ satisfy the same Bessel equation, $r(J_mf_m'-J_m'f_m)$ is constant. Smoothness of $U$ at the origin and \eqref{eq-Besselasy} show that this constant is zero. As $J_m$ has no zeros on a sufficiently small interval $(0,\delta)$, it follows that $f_m=c_mJ_m$ there. Uniqueness for the ordinary differential equation extends this identity to all $r>0$.

For every $R>0$ and integer $k\geq 1$, integration by parts in $\theta$ yields
\[
\sup_{0\leq r\leq R}|f_m(r)|\leq C_{R,k}(1+|m|)^{-k}.
\]
Hence the Fourier series converges uniformly on every disk and gives
\[
U(r,\theta)=\sum_{m\in \bZ}c_mJ_m(r)e^{im\theta}.
\]
By the defining power series, each term extends smoothly across the origin and satisfies the same equation on $\bR^2$. Thus, for $0<R<R'$, interior elliptic estimates give
\[
\|U-\sum_{|m|\leq M}c_mJ_m(r)e^{im\theta}\|_{C^k(\bar B_R)}\leq C_{R,R',k}\|U-\sum_{|m|\leq M}c_mJ_m(r)e^{im\theta}\|_{L^{\infty}(B_{R'})}\to 0.
\]
This proves the asserted convergence.

Finally, since $U$ is real, $f_{-m}=\overline{f_m}$. Together with $J_{-m}=(-1)^mJ_m$, this gives
\[
c_{-m}=(-1)^m\overline{c_m}.
\]
\end{proof}

\subsection{Tensor divergence and determinant estimates}\label{sec-A.3}
In an isothermal coordinate disk, write $g=e^{2\sigma}(dx^2+dy^2)$. In the coordinate formulas below, tensors are represented by their associated endomorphism matrices and $1$-forms by the components of their metric-dual vectors, all in the coordinate frame $(\partial_x,\partial_y)$.

\begin{prop}\label{prop-divgT}
Let $T$ be a locally integrable self-adjoint endomorphism field. Then
\begin{align}
\divg_gT=e^{-2\sigma}(\divg_0T+(2T-(\tr T)I)\nabla_0\sigma)
\end{align}
in distributions.
\end{prop}
\begin{proof}
Use the local orthonormal frame $e_1=e^{-\sigma}\partial_x$, $e_2=e^{-\sigma}\partial_y$. The Levi-Civita connection satisfies
\[
\nabla_{e_i}e_j=e_j(\sigma)e_i-\delta_{ij}\nabla \sigma.
\]
Substituting this formula into the definition of the divergence gives
\[\begin{aligned}
\divg T=&\la (\nabla_{e_i}T)e_i,e_k\ra e_k\\
=&\nabla_{e_i}\la Te_i,e_k\ra e_k-\la Te_i,\nabla_{e_i}e_k\ra e_k - T\nabla_{e_i}e_i\\
=&e^{-2\sigma}\divg_0T-\la Te_i,e_k(\sigma)e_i-\delta_{ik}\nabla \sigma\ra e_k+T\nabla\sigma\\
=&e^{-2\sigma}\divg_0T-(\tr T) \nabla\sigma+2T\nabla\sigma\\
=&e^{-2\sigma}(\divg_0T+(2T-(\tr T)I)\nabla_0\sigma).
\end{aligned}\]
Local smooth approximation extends the formula to locally integrable $T$.
\end{proof}

\begin{lem}\label{lem-inregT}
Let $1<p<\infty$, let $U\subset M$ be open, and let $T\in L^p(U)$ be a self-adjoint endomorphism field with constant trace $c$. Suppose its distributional divergence belongs to $L^p(U)$. Then, for every smooth domain $V\Subset U$,
\begin{align}\label{eq-inregT}
\|T\|_{W^{1,p}(V)}\leq C_{U,V,p,g}(\|T\|_{L^p(U)}+\|\divg T\|_{L^p(U)}).
\end{align}
\end{lem}
\begin{proof}
By localization, we may assume $V\Subset U$ are smooth domains and that $\overline{U}$ is contained in an isothermal coordinate chart. Set
\[
T=\frac{1}{2}\begin{pmatrix}c+a&b\\b&c-a\end{pmatrix},\qquad a,b\in L^p(U).
\]
By Proposition \ref{prop-divgT},
\[
\frac{1}{2}\begin{pmatrix}a_x+b_y\\b_x-a_y\end{pmatrix}=e^{2\sigma}\divg T-(2T-cI)\nabla_0\sigma\in L^p(U).
\]
Let $w_1,w_2\in W^{2,p}(U)\cap W_0^{1,p}(U)$ be the unique solutions of
\[
\Delta_0w_1=a_x+b_y,\qquad \Delta_0w_2=b_x-a_y.
\]
The Dirichlet estimates give
\[
\|w_1\|_{W^{2,p}(U)}\leq C_{U,p,g}\|a_x+b_y\|_{L^p(U)},\qquad \|w_2\|_{W^{2,p}(U)}\leq C_{U,p,g}\|b_x-a_y\|_{L^p(U)}.
\]
Consequently,
\[
\begin{aligned}
\Delta_0(a-\partial_xw_1+\partial_yw_2)=&0,\\
\Delta_0(b-\partial_yw_1-\partial_xw_2)=&0
\end{aligned}
\]
in distributions. By Weyl's lemma, both expressions are smooth harmonic functions in $U$. The interior estimates give
\[
\|a\|_{W^{1,p}(V)}+\|b\|_{W^{1,p}(V)}\leq C_{U,V,p}\left(\|a\|_{L^p(U)}+\|b\|_{L^p(U)}+\|w_1\|_{W^{2,p}(U)}+\|w_2\|_{W^{2,p}(U)}\right).
\]
Since $c$ is constant and $|c|\leq \sqrt{2}|T|_g$, we have \eqref{eq-inregT}.
\end{proof}

\begin{prop}\label{prop-convdetT}
Let $T_j$ and $T$ be self-adjoint endomorphism fields such that
\[
T_j\rightharpoonup T\qquad \text{in }L^2_{\loc}(M).
\]
Suppose that, for some $1<p<\infty$, $\divg_gT_j$ are uniformly bounded in $L^p_{\loc}(M)$. Then
\[
\det T_j\to \det T\quad \text{in }\cD'(M).
\]
\end{prop}
\begin{proof}
Choose an isothermal coordinate disk $U$ whose closure is contained in the coordinate domain, and write $g=e^{2\sigma}(dx^2+dy^2)$. Then by Proposition \ref{prop-divgT},
\[
\divg_0T_j=e^{2\sigma}\divg T_j-(2T_j-(\tr T_j)I)\nabla_0\sigma.
\]
Let $w_j,w\in H^2(U)\cap H_0^1(U)$ be the unique solutions of
\[
\Delta_0w_j=\tr T_j,\qquad \Delta_0w=\tr T,
\]
and define
\[
R_j=T_j+\nabla^2_0w_j-(\Delta_0w_j)I,\qquad R=T+\nabla^2_0w-(\Delta_0w)I.
\]
Then $R_j$ and $R$ are self-adjoint and satisfy
\[
\tr R_j=0,\qquad \divg_0R_j=\divg_0T_j.
\]
The Dirichlet estimates give
\[
\|w_j\|_{H^2(U)}+\|R_j\|_{L^2(U)}\leq C_U\|T_j\|_{L^2(U)}.
\]
Set $q=\min\{p,2\}>1$. Since $R_j$ has constant trace zero, Lemma \ref{lem-inregT} yields
\[\begin{aligned}
\|R_j\|_{W^{1,q}(V)}\leq& C_{U,V,q}(\|R_j\|_{L^q(U)}+\|\divg_0R_j\|_{L^q(U)})\\
\leq&C_{U,V,q}(\|T_j\|_{L^2(U)}+\|\divg_0T_j\|_{L^q(U)}).
\end{aligned}\]
This holds for every coordinate disk $V\Subset U$, and the right-hand side is uniformly bounded in $j$ by the hypotheses. 

The bounded linear dependence of $w_j$ on $\tr T_j$ identifies its weak $H^2$ limit as $w$, and hence $R_j\rightharpoonup R$ in $L^2(U)$. Rellich compactness and uniqueness of these weak limits therefore give
\[
\nabla_0w_j\to \nabla_0w\quad \text{in }L^2(U),\qquad \nabla^2_0w_j\rightharpoonup \nabla^2_0w\quad \text{in }L^2(U),\qquad R_j\to R\quad \text{in }L^2_{\loc}(U).
\]
Using \eqref{eq-CH}, the definition of $R_j$, and $\tr R_j=0$, we obtain
\[\begin{aligned}
2\det T_j=&(\Delta_0w_j)^2-|\nabla_0^2w_j|^2+2\la R_j,\nabla_0^2w_j\ra-|R_j|^2\\
=&2\det\nabla_0^2w_j+2\la R_j,\nabla_0^2w_j\ra-|R_j|^2.
\end{aligned}\]
The last two terms converge in distributions by strong $L^2_{\loc}$-convergence of $R_j$ and the weak $L^2$ convergence of $\nabla_0^2w_j$. To handle the first term, use the identity
\[
2\det\nabla_0^2w_j=\divg_0((\Delta_0w_j)\nabla_0w_j-\nabla_0^2w_j\nabla_0w_j)
\]
and
\[
(\Delta_0w_j)\nabla_0w_j-\nabla_0^2w_j\nabla_0w_j\to (\Delta_0w)\nabla_0w-\nabla_0^2w\nabla_0w\quad \text{in }\cD'(U).
\]
Taking divergences gives
\[
\det \nabla_0^2w_j\to \det \nabla_0^2w\quad \text{in }\cD'(U).
\]
Combining this convergence with the preceding determinant identity proves the assertion on $U$, and hence on $M$ by localization.
\end{proof}

\end{document}